\documentclass[11pt]{amsart}
\usepackage[T1]{fontenc}
\usepackage{lmodern}
\usepackage[a4paper,margin=28mm]{geometry}
\usepackage{mathtools,amssymb,mathrsfs,booktabs,array,longtable,enumitem,microtype}
\usepackage[hidelinks,pagebackref,bookmarksnumbered]{hyperref}
\renewcommand*{\backref}[1]{}
\renewcommand*{\backrefalt}[4]{%
  \ifcase#1\relax
  \or\space(Cited on page~#2.)%
  \else\space(Cited on pages~#2.)%
  \fi}
\hypersetup{pdfauthor={Yifan Luo, Tianze Wang and Haigang Zhou},pdftitle={Explicit Formulas for Fourier Coefficients of Cusp Forms}}
\numberwithin{equation}{section}
\newtheorem{theorem}{Theorem}[section]
\newtheorem{proposition}[theorem]{Proposition}
\newtheorem{lemma}[theorem]{Lemma}
\newtheorem{corollary}[theorem]{Corollary}
\theoremstyle{definition}
\newtheorem{definition}[theorem]{Definition}

\theoremstyle{remark}

\newcommand{\Q}{\mathbb Q}
\newcommand{\Z}{\mathbb Z}
\newcommand{\C}{\mathbb C}
\newcommand{\F}{\mathbb F}
\newcommand{\OO}{\mathcal O}
\newcommand{\HH}{\mathfrak H}
\newcommand{\HN}{H^{(N_1,N_2)}}
\newcommand{\Aut}{\operatorname{Aut}}
\newcommand{\Span}{\operatorname{span}}
\newcommand{\nrd}{\mathrm n}
\newcommand{\trd}{\mathrm{tr}}
\newcommand{\Eis}{\mathrm{Eis}}
\newcommand{\cusp}{\mathrm{cusp}}
\newcommand{\new}{\mathrm{new}}
\newcommand{\SL}{\mathrm{SL}}
\newcommand{\Uop}{\mathcal U_p}
\newcommand{\Vop}{\mathcal V_p}
\newcommand{\Xop}{\mathcal X_p}
\newcommand{\Pop}{\mathcal P_p}
\newcommand{\kr}[2]{\left(\frac{#1}{#2}\right)}

\allowdisplaybreaks[2]
\setlist[enumerate]{label=\textup{(\arabic*)},leftmargin=*,itemsep=3pt}
\setlist[itemize]{leftmargin=*,itemsep=2pt}
\newcommand{\CT}{\operatorname{CT}}
\newcommand{\R}{\mathbb R}
\title[Explicit Formulas for Fourier Coefficients]
{Explicit Formulas for Fourier Coefficients of weight-two Cusp Forms of nonsquare level}

\begin{document}
\author[Yifan Luo, Tianze Wang and Haigang Zhou]{Yifan Luo$^{1}$, Tianze Wang$^{1,2}$ and Haigang Zhou$^{3}$}

\address{$^{1}$Institute of Mathematics, Henan Academy of Sciences, Zhengzhou, China, 450046}
\email{kotori@hnas.ac.cn}

\address{$^{2}$School of Mathematics and Statistics, North China University of Water Resources\\ and Electric Power, Zhengzhou, China, 450046}
\email{wtz@ncwu.edu.cn}

\address{$^{3}$School of Mathematical Sciences, Tongji University, Shanghai, China, 200092}
\email{haigangz@tongji.edu.cn}

\begin{abstract}
Let $f$ be a normalized weight-two newform of nonsquare primitive
level $N$ and trivial character. We express $a_n(f)$ as a finite
linear combination of modified Hurwitz class numbers and divisor
sums for every $n\geq1$, including indices with $(n,N)>1$. For each definite
pair of product $N$, we construct a cusp form from a Jacobi
theta average by setting $z=0$ and subtracting the Eisenstein
part. Its projection onto the newspace is independent of the
pair and equals twice the sum of all normalized newforms of
primitive level $N$. We prove this identity using the Brandt
trace, local fixed vectors and an identity for moving even
prime powers between the parameters. A polynomial in Hecke operators away from $N$
then recovers $f$ from any one of these cusp forms.
\end{abstract}
\maketitle

\section{Introduction}
\label{sec:introduction}

Let $q=e^{2\pi i\tau}$ and let
$\eta(\tau)=q^{1/24}\prod_{j\geq1}(1-q^j)$ be the Dedekind
eta function. For the normalized newform
$f_{27\mathrm a}=\eta(3\tau)^2\eta(9\tau)^2$ of level $27$ and
every $n\geq1$ we have
\[
\begin{aligned}
 [q^n]f_{27\mathrm a}
  ={}&\frac12\sum_{r^2\leq4n}H^{(27,1)}(4n-r^2)\\
     &-\sigma_1(n)+4\sigma_1(n/3)-12\sigma_1(n/9)+27\sigma_1(n/27).
\end{aligned}
\]
Here $H^{(27,1)}$ is the modified Hurwitz class number defined
in Section~\ref{sec:average}, and $\sigma_1(x)=\sum_{d\mid x}d$
for positive integers $x$, with value zero otherwise. The sum
runs over integers $r$ and includes the terms of discriminant
zero. In particular the formula applies when $3\mid n$.

The space $S_2(\Gamma_0(27))$ is one-dimensional, so a cusp
form in this space is determined by its first coefficient.
In higher dimension a single class-number series can contain
several newforms, their Galois conjugates and contributions from
lower levels. 
We determine which newforms of primitive level $N$ occur in the series and establish a method for recovering the Fourier coefficients of any prescribed newform. 
Both problems are addressed in weight two, with trivial character and nonsquare $N$.
 The operators we use to separate
the forms have indices prime to $N$. The coefficient we seek may
have any positive index.

The discriminants in the opening formula already occur in the
Kronecker--Hurwitz class number relation. With the convention
$H(0)=-1/12$, it reads
\[
 \sum_{r^2\leq4n}H(4n-r^2)
   =2\sigma_1(n)-\sum_{d\mid n}\min(d,n/d).
\]
The integer $r^2-4n$ is the discriminant of the polynomial
$X^2-rX+n$ attached to trace $r$ and determinant $n$. These
discriminants enter the elliptic terms of the Eichler--Selberg
trace formula. In weight two and level one, the vanishing of
$S_2(\mathrm{SL}_2(\Z))$ gives precisely the relation above.
For $\Gamma_0(N)$, Hijikata~\cite{Hij74} gave an explicit
formula for the traces of Hecke operators on cusp forms.

For weight two and trivial character, put
$g=\sum_f f$, where $f$ runs over the normalized newforms of
primitive level $N$ and distinct conjugates are counted separately.
Its coefficients are the Hecke traces on the newspace
$S_2^{\new}(N)$. Applying $T_m$ for $(m,N)=1$ gives
\[
 [q^n]T_mg=\sum_f a_m(f)a_n(f)
   =\operatorname{Tr}\bigl(T_mT_n\mid S_2^{\new}(N)\bigr).
\]
Since distinct newforms have distinct eigensystems away from
$N$, one can isolate a summand by taking a linear combination
of these identities as $m$ varies. The use of trace forms in
computations is well established. For example, PARI/GP builds a
basis of the newspace from Hecke translates of its trace form
\cite[\texttt{mftrace.c}, function \texttt{mfnewinit}]{PARI}.

On the ideal classes of a definite quaternion order, Hecke
operators are represented by Brandt matrices. Their entries count
ideals of a prescribed relative norm. The associated theta series
play a central role in the basis problem, which asks how much
of a space of modular forms they span. Pizer~\cite{Piz80} studied
levels of the form $p^2M$, and Hijikata, Pizer and
Shemanske~\cite{HPS89} treated the basis problem for
$\Gamma_0(N)$. We investigate the projection onto the newspace of a single weighted average of theta series.

Recording the trace as well as the norm gives a Jacobi theta
series. Boylan, Skoruppa and Zhou~\cite[Main Theorem]{BSZ19}
expressed a weighted average of such series for maximal orders
in terms of modified class numbers. Li, Skoruppa and
Zhou~\cite[Main Theorem]{LSZ22} obtained an analogous formula for
Eichler orders of squarefree level. Li~\cite[Sections~3--5]{Li}
applied this formula to modular forms of weights $3/2$ and $2$
and to point counts on elliptic curves. For the orders used here
we draw on the Jacobi transformation law in
\cite[Corollary~5.4]{LWZ1} and the ternary genus formula in
\cite[Theorem~1.2, $\delta=1$]{LWZ2}.

We set the Jacobi variable equal to zero, thereby summing over
the traces $r$. The constant terms at the cusps determine the
Eisenstein contribution and give the divisor sums in our formula.
Changing the local orders while keeping $N$ fixed can change the
resulting cusp form. We prove that its projection onto the
newspace is always $2g$. Thus for every definite pair of product
$N$ the same trace form occurs, with the same normalization.
Only the oldspace contribution can vary. This assertion covers
all nonsquare levels, including those with repeated prime factors
such as $27=3^3$.

Fix positive integers $N_1,N_2$ with
\begin{equation}\label{eq:coprime}
 (N_1,N_2)=1,\qquad N=N_1N_2.
\end{equation}
Write $N_1=s^2N_0$ with $N_0$ squarefree. We call the pair
\emph{definite} if
\begin{equation}\label{eq:definite}
 \mu(N_0)=-1,
\end{equation}
where $\mu$ is the M\"obius function. Thus the quaternion algebra
ramified at the primes dividing $N_0$ and at infinity is definite.
Every nonsquare positive integer $N$ is the product of a definite
pair. Indeed, one may take $(p^v,N/p^v)$ for any $p^v\parallel N$
with $v$ odd.

For a definite pair, write $\HN(D)$ for the modified Hurwitz class
number of $D$ in the $\delta=1$ normalization of
Luo--Wang--Zhou \cite[Definition~5.1 and Table~3, pp.~21--22]{LWZ2}.
Its local factors are given in Section~\ref{sec:average}. In the definite range,
\[
 \HN(0)=\frac{N}{12}
   \prod_{p\mid N_1}(1-p^{-1})\prod_{p\mid N_2}(1+p^{-1}).
\]
Define a multiplicative function $\lambda$
on the divisors of $N$ by $\lambda(1)=1$. For $p^v\parallel N$, put
$\epsilon_p=-1$ if $p\mid N_1$ and $\epsilon_p=1$ if $p\mid N_2$,
and set
\[
 \lambda(p^j)=
 \begin{cases}
  \epsilon_p^j p^{j-1}(p-\epsilon_p),&1\le j<v,\\
  (\epsilon_p p)^v,&j=v.
 \end{cases}
\]
For $k\ge1$, put
\begin{equation}\label{eq:intro-F}
 \begin{aligned}
 b(k)&=\sum_{\substack{r\in\Z\\ r^2\le4k}}\HN(4k-r^2)
      -2\sum_{e\mid(k,N)}\lambda(e)\sigma_1(k/e),\\
 F=F_{N_1,N_2}&=\sum_{k\ge1} b(k)q^k.
 \end{aligned}
\end{equation}
Section~\ref{sec:restriction} proves that $F\in S_2(\Gamma_0(N))$.
Let $\mathcal S_N^{\mathrm{new}}$ denote the set of normalized
weight-two newforms of primitive level $N$ and trivial character,
with distinct Galois conjugates counted separately. Write
$S_2^{\mathrm{old}}(N)$ for the subspace spanned by oldforms
from proper divisor levels.

\begin{theorem}
\label{thm:newform-coverage}
Let $N$ be nonsquare, and let $(N_1,N_2)$ be any definite pair
with $N_1N_2=N$. Then
\[
  F_{N_1,N_2}
  =2\sum_{f\in\mathcal S_N^{\mathrm{new}}} f+F_{\mathrm{old}},
  \qquad F_{\mathrm{old}}\in S_2^{\mathrm{old}}(N).
\]
\end{theorem}

Theorem~\ref{thm:newform-coverage} identifies the part of $F$
common to all the pairs of product $N$. Our aim is to recover
$a_n(f)$ for a specified $f\in\mathcal S_N^{\new}$. We isolate
$2f$ from the other newforms and from $F_{\mathrm{old}}$ by using
the Hecke action on the entire series $F$.

For $(m,N)=1$, let $T_m$ be the weight-two Hecke operator
normalized by
\[
 [q^n]T_mg=\sum_{d\mid(m,n)}d\,[q^{mn/d^2}]g .
\]
On the rational cyclic space
\[
 W=\Span_{\Q}\{T_mF:(m,N)=1\},
\]
choose a \emph{separating operator} $T$, a finite integral linear
combination of these $T_m$ with distinct eigenvalues on
$W\otimes_{\Q}\C$. Section~\ref{sec:newform-coefficients} constructs
such a $T$ from finitely many coefficients $b(k)$. Put
\[
 P(X)=\det(XI_W-T|_W),\qquad Q_\alpha(X)=P(X)/(X-\alpha)
 \quad\text{for }P(\alpha)=0 .
\]
Fix an expression for $T$ as above. Using the Hecke multiplication
rule, write
\[
 Q_\alpha(T)=\sum_{\substack{m\geq1\\(m,N)=1}}c_{\alpha,m}T_m ,
\]
where only finitely many $c_{\alpha,m}$ are nonzero.

\begin{theorem}
\label{thm:main-coefficients}
Let $N$ be nonsquare, let $(N_1,N_2)$ be any definite pair of
product $N$, and let $f=\sum_{n\ge1}a_n(f)q^n$ be a normalized
weight-two newform of primitive level $N$ and trivial character.
Write $\alpha_f$ for the eigenvalue of $T$ on $f$. Then $\alpha_f$
is a simple root of $P$, and $\Q(\alpha_f)$ is the coefficient
field $K_f=\Q(a_n(f):n\ge1)$. For every $n\ge1$,
\begin{equation}\label{eq:intro-coefficients}
 a_n(f)
 =\frac{[q^n]\,Q_{\alpha_f}(T)F}{2Q_{\alpha_f}(\alpha_f)}
 =\frac{1}{2Q_{\alpha_f}(\alpha_f)}
   \sum_{\substack{m\ge1\\(m,N)=1}}c_{\alpha_f,m}
   \sum_{d\mid(m,n)}d\,b(mn/d^2).
\end{equation}
Here $b(k)$ is the sum of modified Hurwitz class numbers with the
divisor sum correction in \eqref{eq:intro-F}. The coefficients
$c_{\alpha_f,m}$ lie in $K_f$ and are independent of $n$.
\end{theorem}

The choice of the root $\alpha_f$ specifies the eigensystem to
be recovered. Some roots of $P$ may belong to lower levels.
For a form of primitive level $N$, the projection is exactly
$2f$ as an identity of modular forms. This explains why the
coprimality condition on $m$ in \eqref{eq:intro-coefficients}
imposes no restriction on $n$.

The eta-quotient criterion and the cusp order formula
\cite[Theorems~1.64 and~1.65]{Ono} put
$\eta(3\tau)^2\eta(9\tau)^2$ in $S_2(\Gamma_0(27))$ with trivial
character and first term $q$. The genus formula
\cite[Proposition~6.1]{Stein} gives dimension one at level $27$
and zero at each proper divisor level. The product is therefore
$f_{27\mathrm a}$. For the pair $(27,1)$ the local formulas of
Section~\ref{sec:average} give
\[
 H^{(27,1)}(0)=\tfrac32,\quad H^{(27,1)}(3)=0,\quad
 H^{(27,1)}(4)=1 .
\]
Thus $b(1)=2\cdot\tfrac32+2\cdot0+1-2=2$. Once we know that
$F_{27,1}$ is cuspidal, this proves $F_{27,1}=2f_{27\mathrm a}$.
Now $\lambda(1),\lambda(3),\lambda(9),\lambda(27)$ are
$1,-4,12,-27$, respectively. Substitution in \eqref{eq:intro-F}
gives the opening formula.

Section~\ref{sec:average} gives the local class numbers and
their prime-power recursions. In Section~\ref{sec:restriction}
we obtain the Jacobi average \eqref{eq:average} from the ternary
genus formula \eqref{eq:ternary-input}, compute its Eisenstein
projection after restriction, and determine when $F$ vanishes.
Section~\ref{sec:coverage} proves Theorem~\ref{thm:newform-coverage}.
The factor $2$ comes from passing from order types to ideal
classes in the Brandt trace. Local fixed spaces give multiplicity
one when every prime in $N_1$ has odd exponent. The identity
\eqref{eq:even-power-transfer-F} moves even powers between the
parameters without changing the newspace projection.
Section~\ref{sec:newform-coefficients} proves
Theorem~\ref{thm:main-coefficients}. Section~\ref{sec:examples}
treats levels $30$ and $35$, where one must separate a lower-level
form and a pair of conjugate newforms, respectively. For
each nonzero $F_{N_1,N_2}$ with $N\leq100$, Appendix~\ref{app:polynomials}
lists the newform orbits, a separating Hecke operator $T$ and its
characteristic polynomial $P(X)$ on $W$.

\section{Generalized Hurwitz class numbers and local formulas}
\label{sec:average}\label{sec:preliminaries}

\subsection{Hurwitz class numbers and local modifications}

We use the Hurwitz class number with
\[
 H(0)=-\frac1{12},\qquad H(3)=\frac13,\qquad H(4)=\frac12.
\]
For $D>0$ with $D\equiv0,3\pmod4$, $H(D)$ is the sum of
$2/|\Aut(F)|$ over the $\SL_2(\Z)$-classes of positive
definite integral binary quadratic forms $F$ of discriminant $-D$.
Here $\Aut(F)$ denotes the proper automorphism group in
$\SL_2(\Z)$. For ternary forms we use the full
integral automorphism group.
Imprimitive forms are included. Set $H(D)=0$ when $D>0$
and $D\not\equiv0,3\pmod4$.

We use the $\delta=1$ class numbers $H^{(N_1,N_2)}$ of
\cite[Definition~5.1 and Table~3, pp.~21--22]{LWZ2} in a form
convenient for our calculations. Suppose $(N_1,N_2)=1$.
For $D>0$ with $-D$ a discriminant, let $f$ be the largest
positive integer supported on the primes dividing $N=N_1N_2$
such that $D/f^2$ is again the absolute value of a negative
discriminant. Let
\[
 d=D/f^2,\qquad t=v_p(f),\qquad v=v_p(N),\qquad
 \chi=\kr{-d}{p}.
\]
Then
\begin{equation}\label{eq:def-H}
 H^{(N_1,N_2)}(D)=H(d)\prod_{p\mid N} A_p(D;N_1,N_2).
\end{equation}
The local factor for $p\mid N_1$ is
\begin{equation}\label{eq:local-minus}
 A_p(D;N_1,N_2)=
 \begin{cases}
 0,&2t+1<v,\ p\mid d,\\
 p^{2t}(1-\chi),&2t+1<v,\ p\nmid d,\\
 p^{v-1}(1-\chi),&2t+1\geq v,\ v\text{ odd},\\
 p^{v/2-1+t}(p-\chi)-p^{v-1}(1-\chi),
       &2t+1\geq v,\ v\text{ even}.
 \end{cases}
\end{equation}
For $p\mid N_2$, the factor is
\begin{equation}\label{eq:local-plus}
 A_p(D;N_1,N_2)=
 \begin{cases}
 0,&2t+1<v,\ p\mid d,\\
 p^{2t}(1+\chi),&2t+1<v,\ p\nmid d,\\
 \dfrac{2p^{(v-1)/2+t}(p-\chi)
       -(p+1)p^{v-1}(1-\chi)}{p-1},
       &2t+1\geq v,\ v\text{ odd},\\[2mm]
 \dfrac{p+1}{p-1}
 \left\{p^{v/2-1+t}(p-\chi)-p^{v-1}(1-\chi)\right\},
       &2t+1\geq v,\ v\text{ even}.
 \end{cases}
\end{equation}
At $p=2$ the symbol is the Kronecker symbol. In determining
$t$, division by $4$ is allowed only when the resulting negative
integer is still a discriminant.
Write $N_1=s^2N_0$ with $N_0$ squarefree, and let $\omega(N_0)$ count its prime factors. The constant term is
\begin{equation}\label{eq:H-zero}
 H^{(N_1,N_2)}(0)
 =
 (-1)^{\omega(N_0)+1}\frac{N}{12}
 \prod_{p\mid N_1}(1-p^{-1})
 \prod_{p\mid N_2}(1+p^{-1}).
\end{equation}
For squarefree $N$, these are the modified class numbers of
Li--Skoruppa--Zhou \cite[Section~1]{LSZ22}. With $f_p=p^t$ the
local factors above give the positive-index formula in
\cite[Eq.~(1), p.~67]{Li}, and \eqref{eq:H-zero} agrees with the
value at zero on the same page.
All values at $D\equiv 1,2\pmod4$ are zero. In expressions
such as $H^{(N_1,N_2)}(D/p^2)$ the value is also zero if the
argument is not an integer.

\subsection{Definite quaternion orders and ternary norm forms}
In this subsection, assume that $(N_1,N_2)$ is definite.
Let $Q$ be the quaternion algebra over $\Q$ ramified at infinity
and at exactly the finite primes dividing $N_0$.
We denote its reduced norm and reduced trace by
$\nrd$ and $\trd$, respectively.

An \emph{order} in $Q$ is a subring $\OO\subset Q$
containing $1$ which is a free $\Z$-module of rank four
and satisfies
\[
 \OO\otimes_{\Z}\Q=Q.
\]
For every prime $p$, put
\[
 Q_p=Q\otimes_{\Q}\Q_p,\qquad
 \OO_p=\OO\otimes_{\Z}\Z_p.
\]
Thus $\OO_p$ is a $\Z_p$-order in $Q_p$.
The algebra $Q_p$ is a division algebra when $p\mid N_0$,
and is isomorphic to $M_2(\Q_p)$ otherwise.

For each prime $p$, let $R_p$ be the ring of integers
in the unramified quadratic extension of $\Q_p$.
For $\alpha\in R_p$, write $\bar\alpha$ for its image
under the nontrivial automorphism of this extension.

We use the notion of level in
\cite[Definition~3.4, p.~13]{LWZ2}.

\begin{definition}
\label{def:order-level}
An order $\OO$ in $Q$ is of
\emph{level $(N_1,N_2)$} if its localizations satisfy
the following conditions, where all isomorphisms
are over $\Z_p$.

\begin{enumerate}
\item
If $p^{2u+1}\parallel N_1$, with $u\geq0$, then
\[
 \OO_p\simeq
 \left\{
 \begin{pmatrix}
  \alpha & p^u\beta\\
  p^{u+1}\bar\beta & \bar\alpha
 \end{pmatrix}
 :\alpha,\beta\in R_p
 \right\}.
\]

\item
If $p^{2u}\parallel N_1$, with $p$ odd and $u\geq1$,
choose a nonsquare unit $\epsilon\in\Z_p^\times$.
Then
\[
 \OO_p\simeq
 \left\{
 M\in M_2(\Z_p):
 M\equiv
 \begin{pmatrix}
  a & \epsilon b\\
  b & a
 \end{pmatrix}
 \pmod{p^u}
 \text{ for some }a,b\in\Z_p
 \right\}.
\]
Equivalently, this is the order
$R_p+p^uM_2(\Z_p)$ under the embedding
\[
 R_p=\Z_p[\sqrt{\epsilon}]
 \hookrightarrow M_2(\Z_p),\qquad
 a+b\sqrt{\epsilon}\longmapsto
 \begin{pmatrix}
  a & \epsilon b\\
  b & a
 \end{pmatrix}.
\]

\item
If $2^{2u}\parallel N_1$, with $u\geq1$, then
\[
 \OO_2\simeq
 \left\{
 M\in M_2(\Z_2):
 M\equiv
 \begin{pmatrix}
  a+b & b\\
  b & a
 \end{pmatrix}
 \pmod{2^u}
 \text{ for some }a,b\in\Z_2
 \right\}.
\]
Equivalently, this is $R_2+2^uM_2(\Z_2)$, where
$R_2$ is embedded as
\[
 R_2=
 \Z_2\left[
 \begin{pmatrix}
  1&1\\
  1&0
 \end{pmatrix}
 \right].
\]

\item
If $p\nmid N_1$, then
\[
 \OO_p\simeq
 \left\{
 \begin{pmatrix}
  a&b\\
  N_2c&d
 \end{pmatrix}
 :a,b,c,d\in\Z_p
 \right\}.
\]
In particular, if $p^v\parallel N_2$, this is an
Eichler order of local level $p^v$. If $p\nmid N$,
it is the maximal order $M_2(\Z_p)$.
\end{enumerate}
\end{definition}

An odd exponent in $N_1$ corresponds to a division
quaternion algebra, whereas a positive even exponent
in $N_1$ corresponds to the split algebra with the
local order in \textup{(2)} or \textup{(3)}.
Under the displayed matrix realizations, the reduced
trace and reduced norm are the matrix trace and
determinant, respectively.

The genus consists of the orders locally isomorphic to $\OO$
at every prime. Its order types are their global isomorphism classes.
We write $\Aut(\OO)$ for algebra
automorphisms, a finite group distinct from the unit group
$\OO^\times$. Local order isomorphisms preserve $1$,
trace, and norm.

The trace-zero sublattice of $\Z+2\OO$ carries a positive definite
ternary quadratic form given by the reduced norm. In
Section~\ref{sec:restriction} its representation numbers supply
the coefficients of the Jacobi average. For an order $\OO$ in
this genus, let $h_{N_1,N_2}$ denote its number of locally
principal right ideal classes. The type of the left order of a
right ideal depends only on the ideal class, and several ideal
classes can give the same type. We use the sizes of these fibers
to compute both the first cusp coefficient and the Brandt trace.

\subsection{Prime-power recursions}\label{sec:recursion}

Let $N_1,N_2$ be coprime positive integers and let $p\nmid N_1N_2$
be prime. We derive recursions for $H^{(p^aN_1,N_2)}(D)$ and
$H^{(N_1,p^aN_2)}(D)$ as $a$ varies. Throughout this subsection,
the output index $D$ is either $0$ or a positive integer congruent
to $0$ or $3$ modulo $4$. Whenever a coefficient function is
evaluated at any other argument, its value is taken to be zero.
On this domain, define
\begin{align*}
 (\Uop\HN)(D)&=\HN(p^2D),&
 (\Vop\HN)(D)&=\HN(D/p^2),\\
 (\Xop\HN)(D)&=\kr{-D}{p}\HN(D),&
 (\Pop\HN)(D)&=\kr{-D}{p}^{\!2}\HN(D).
\end{align*}
These operators act on the discriminant $D$. In particular,
$\Pop$ removes the terms with $p\mid D$. The operators $U_p$
and $V_p$ in Section~\ref{sec:newform-coefficients} act instead
on Fourier indices.
At $D=0$ these definitions give
\[
\begin{aligned}
 (\Uop\HN)(0)&=(\Vop\HN)(0)=\HN(0),\\
 (\Xop\HN)(0)&=(\Pop\HN)(0)=0.
\end{aligned}
\]

\begin{theorem}\label{thm:recursions}
For $s\geq1$,
\begin{align}
 H^{(p^{2s}N_1,N_2)}
 &=\sum_{j=0}^{s-1}p^{2j}\Vop^j(\Pop-\Xop)\HN
   \nonumber\\
 &\quad+p^{2s-1}(p-1)\Vop^s\HN,\label{eq:even-minus}\\
 H^{(N_1,p^{2s}N_2)}
 &=\sum_{j=0}^{s-1}p^{2j}\Vop^j(\Pop+\Xop)\HN
   \nonumber\\
 &\quad+p^{2s-1}(p+1)\Vop^s\HN.\label{eq:even-plus}
\end{align}
For $s\geq0$,
\begin{align}
 H^{(p^{2s+1}N_1,N_2)}
 &=\sum_{j=0}^{s-1}p^{2j}\Vop^j(\Pop-\Xop)\HN
   \nonumber\\
 &\quad+p^{2s}\Vop^s H^{(pN_1,N_2)},\label{eq:odd-minus}\\
 H^{(N_1,p^{2s+1}N_2)}
 &=\sum_{j=0}^{s-1}p^{2j}\Vop^j(\Pop+\Xop)\HN
   \nonumber\\
 &\quad+p^{2s}\Vop^s H^{(N_1,pN_2)}.\label{eq:odd-plus}
\end{align}
The empty sums are zero, and
\begin{equation}\label{eq:exponent-one}
\begin{aligned}
 H^{(pN_1,N_2)}&=(\Uop-p)\HN,\\
 H^{(N_1,pN_2)}&=(p+2-\Uop)\HN.
\end{aligned}
\end{equation}
\end{theorem}
\begin{proof}
First let $-D$ be a negative discriminant. Write $D=p^{2t}d$, where $-d$ is a
discriminant and $-d/p^2$ is not an integral discriminant.
Let $\chi=\kr{-d}{p}$. The classical conductor formula,
\cite[Proposition~3.2, p.~6495]{BSZ19}, with the local factors at
$N_1N_2$ unchanged, gives
\begin{equation}\label{eq:gamma}
 \HN(p^{2t}d)
 =\frac{p^{t+1}-1-\chi(p^t-1)}{p-1}\HN(d).
\end{equation}
This also proves \eqref{eq:exponent-one} by direct substitution
in \eqref{eq:local-minus} and \eqref{eq:local-plus}.

Suppose first that $t<s$. In the sums in
\eqref{eq:even-minus}--\eqref{eq:odd-plus}, the terms with
$j<t$ vanish because their arguments are divisible by $p$,
and the terms with $j>t$ have inadmissible arguments.
The only possible term is
\[
 p^{2t}(\chi^2\mp\chi)\HN(d).
\]
It vanishes if $p\mid d$ and is
$p^{2t}(1\mp\chi)\HN(d)$ otherwise. These are exactly the
first two cases of the local factors.

Suppose that $t\geq s$. Every term in the finite sums vanishes.
For \eqref{eq:even-minus}, the remaining local factor is
\[
 p^{2s-1}\{p^{t-s+1}-1-\chi(p^{t-s}-1)\}
 =p^{s-1+t}(p-\chi)-p^{2s-1}(1-\chi).
\]
This is the even case of \eqref{eq:local-minus}. Multiplication
by $(p+1)/(p-1)$ proves \eqref{eq:even-plus}. For an odd exponent,
the last term is $p^{2s}$ times the exponent-one local
factor at $p^{2(t-s)}d$, giving the two odd cases.

At $D=0$, all finite sums vanish. Raising an exponent in
$N_1$ or $N_2$ by two multiplies the constant term by $p^2$.
Introducing $p^2$ multiplies it by $p(p-1)$ on the $N_1$
side and by $p(p+1)$ on the $N_2$ side. Introducing $p$
multiplies it by $1-p$ on the $N_1$ side and by $p+1$
on the $N_2$ side. These statements follow directly from
\eqref{eq:H-zero} and prove all the asserted constant terms.
\end{proof}

\begin{corollary}\label{cor:U-recursion}
For $a\geq3$,
\[
\begin{aligned}
 \Uop H^{(p^aN_1,N_2)}&=p^2H^{(p^{a-2}N_1,N_2)},\\
 \Uop H^{(N_1,p^aN_2)}&=p^2H^{(N_1,p^{a-2}N_2)}.
\end{aligned}
\]
For $a=2$,
\begin{equation}\label{eq:U-boundary}
\begin{aligned}
 \Uop H^{(p^2N_1,N_2)}&=p(p-1)\HN,\\
 \Uop H^{(N_1,p^2N_2)}&=p(p+1)\HN,
\end{aligned}
\end{equation}
and for $a=1$,
\begin{equation}\label{eq:U-one}
\begin{aligned}
 \Uop H^{(pN_1,N_2)}&=H^{(pN_1,N_2)},\\
 \Uop H^{(N_1,pN_2)}&=2(p+1)\HN-H^{(N_1,pN_2)}.
\end{aligned}
\end{equation}
\end{corollary}
\begin{proof}
We have $\Uop\Vop\HN=\HN$ and
$\Uop(\Pop\pm\Xop)\HN=0$, including at argument zero.
Applying $\Uop$ to the formulas of
Theorem~\ref{thm:recursions} proves the assertions for $a\geq2$.
The first identity in \eqref{eq:U-one} follows from the
exponent-one factor in \eqref{eq:local-minus}, which is independent
of the exponent $t$ removed from the discriminant.
Finally,
\[
 H^{(N_1,pN_2)}+H^{(pN_1,N_2)}=2\HN,\qquad
 \Uop\HN=p\HN+H^{(pN_1,N_2)}
\]
give the remaining identity.
\end{proof}

The two formulas for even exponents have the same range of
summation. In Section~\ref{subsec:even-transfer} we subtract them
to compare the newspace projections obtained by placing $p^{2s}$
in the first or the second parameter.

\section{Construction of weight-two cusp forms from class numbers}
\label{sec:restriction}

\subsection{From ternary representation numbers to a weight-two series}

For an order $\OO$ of level $(N_1,N_2)$, its theta series records
the norm and trace of each element. The ternary representation
formula evaluates the average of these series over the order types.
We then sum over the traces to obtain a modular form of weight two.

Put $\HH=\{\tau\in\C:\operatorname{Im}\tau>0\}$,
$q=e^{2\pi i\tau}$, and $\zeta=e^{2\pi iz}$.
We write $M_k(N)$ and $S_k(N)$ for modular forms and cusp
forms of weight $k$ on $\Gamma_0(N)$ with trivial character.
Our slash normalization is
\[
 (f|_k\gamma)(\tau)=\det(\gamma)^{k/2}(c\tau+d)^{-k}
 f\left(\frac{a\tau+b}{c\tau+d}\right),
 \qquad
 \gamma=\begin{pmatrix}a&b\\c&d\end{pmatrix},\quad\det\gamma>0.
\]
We use the Petersson decomposition
$M_2(N)=M_2^{\Eis}(N)\oplus S_2(N)$
\cite[Section~5.1 and pp.~160--161]{Stein}.

The space $J_{2,1}(N)$ consists of holomorphic functions
$\phi:\HH\times\C\longrightarrow\C$ satisfying
\begin{align}
 \phi\left(\frac{a\tau+b}{c\tau+d},\frac{z}{c\tau+d}\right)
 &=(c\tau+d)^2\exp\left(\frac{2\pi i c z^2}{c\tau+d}\right)
                  \phi(\tau,z),\label{eq:Jacobi-modular}\\
 \phi(\tau,z+\lambda\tau+\mu)
 &=\exp\{-2\pi i(\lambda^2\tau+2\lambda z)\}\phi(\tau,z),
       \quad\lambda,\mu\in\Z,\label{eq:Jacobi-elliptic}
\end{align}
for $\left(\begin{smallmatrix}a&b\\c&d\end{smallmatrix}\right)
\in\Gamma_0(N)$. At a cusp of width $w$, a term
$q^{j/w}\zeta^r$ in the Fourier expansion after transformation
to that cusp can occur only if $4j/w-r^2\geq0$. At infinity,
$w=1$, so this condition becomes $4n-r^2\geq0$.

If $\phi=\sum c(n,r)q^n\zeta^r$, the elliptic transformation
law gives
$c(n,r)=c(n+\lambda r+\lambda^2,r+2\lambda)$.
Since $4n-r^2$ determines $r$ modulo $2$, the coefficient
at index one depends only on $D=4n-r^2$. We write it as
$C_\phi(D)$ and obtain
\[
 \phi(\tau,z)=\sum_{\substack{n,r\in\Z\\4n-r^2\geq0}}
                    C_\phi(4n-r^2)q^n\zeta^r.
\]
The coefficients with $D=0$ are called singular coefficients.
The cusp space $J_{2,1}^{\cusp}(N)$ is defined by their
vanishing at every cusp, and $J_{2,1}^{\Eis}(N)$ is its
Petersson orthogonal complement.

For each order define
\begin{equation}\label{eq:theta-order}
 \vartheta_{\OO}(\tau,z)
 =\sum_{x\in\OO}q^{\nrd(x)}\zeta^{\trd(x)}.
\end{equation}
Its coefficient $C_{\vartheta_{\OO}}(4n-r^2)$ counts the elements
of norm $n$ and trace $r$.

The norm lattice $(\OO,\nrd)$ has determinant $N^2$ and level $N$
with respect to the bilinear form $B(x,y)=\trd(x\bar y)$.
To see this, we describe the norm at each prime $p$ using
Definition~\ref{def:order-level}.

If $p\nmid N_1$, put $v=v_p(N_2)$. The reduced norm is
\[
 \det\begin{pmatrix}a&b\\p^vc&d\end{pmatrix}
 =ad-p^vbc.
\]
If $p\mid N_1$, put $v=v_p(N_1)$ and write $N_p(x)=x\bar x$
for the norm on $R_p$. In suitable coordinates the reduced norm is
\[
 N_p(a)-p^vN_p(b),\qquad a,b\in R_p.
\]
For odd $v$, this follows by taking the determinant of the matrix
in Definition~\ref{def:order-level}.

For even $v=2u$, the local order is $R_p+p^uM_2(\Z_p)$, where
$R_p$ acts on itself by multiplication. Every $\Z_p$-linear map
on $R_p$ has the form $x\mapsto ax+b\bar x$. Its values at $1$
and at a basis element $\theta$ determine $a,b\in R_p$ uniquely,
since $\theta-\bar\theta$ is a unit. Thus the elements of the
order act as $x\mapsto ax+p^ub\bar x$, whose determinant is
$a\bar a-p^{2u}b\bar b$. The same calculation applies at $p=2$.

The unscaled binary blocks are unimodular. At $p=2$ their
quadratic forms are integral, so their bilinear forms have even
diagonal entries. Their dual lattices are also even, since these
blocks are self-dual. It follows that $\det B=N^2$ and that
$NB^{-1}$ is even integral. At each $p\mid N$ the scaled block
requires the full factor $p^{v_p(N)}$, so the level is exactly $N$.
Since $\OO$ is Gorenstein of reduced discriminant $N$
\cite[Proposition~4.1, pp.~17--18]{LWZ2},
the Jacobi theta law in \cite[Corollary~5.4, p.~34]{LWZ1} gives
\begin{equation}\label{eq:lattice-Jacobi}
 \vartheta_{\OO}\in J_{2,1}(N).
\end{equation}
Its character is trivial because the determinant is a square.

The trace-zero lattice
\[
 S^0=\{y\in\Z+2\OO:\trd(y)=0\}
\]
carries the ternary norm form. The norm--trace identity
from \cite[(4.1), p.~17]{LWZ2} is
\begin{equation}\label{eq:trace-zero}
 C_{\vartheta_{\OO}}(4n-r^2)
 =\#\{y\in S^0:\nrd(y)=4n-r^2\}.
\end{equation}
The map is $x\mapsto 2x-r$, with inverse $y\mapsto(y+r)/2$.
To see that the inverse takes values in $\OO$, write $y=a+2z$
with $a\in\Z$ and $z\in\OO$. Since $\trd(y)=0$, we have
$\trd(z)=-a$, so $\nrd(y)=4\nrd(z)-a^2$. Comparing this with
$4n-r^2$ modulo $4$ gives $a\equiv r\pmod2$, as required.
Consequently the Jacobi and ternary theta series have the same
discriminant coefficients. A genus of integral quadratic lattices
means a collection of lattices isometric over every $\Z_p$ and
over $\R$, without requiring global isometry.

By the order--form correspondence in
\cite[Proposition~4.1 and Corollary~4.2, pp.~17--18]{LWZ2},
the norm forms on the lattices $S^0$ run through the genus
$G_{4N,16N^2,N_1}$ up to equivalence. The discriminant in
this subscript is half the determinant of the ternary bilinear
Gram matrix \cite[Section~2.1, p.~5]{LWZ2}.
Writing $R_f(D)$ for the number of representations of $D$ by $f$,
the case $\delta=1$ of \cite[Theorem~1.2, p.~3]{LWZ2} gives
\begin{equation}\label{eq:ternary-input}
 \sum_{f\in G_{4N,16N^2,N_1}}
 \frac{R_f(D)}{|\Aut(f)|}
 =
 2^{-\omega(N)-1}H^{(N_1,N_2)}(D).
\end{equation}
This includes $D=0$, where the proof compares the genus mass
and $H^{(N_1,N_2)}(0)$ \cite[Section~6.2, pp.~25--26]{LWZ2}.
In this correspondence the full ternary automorphism group
has order $|\Aut(f)|=2|\Aut(\OO)|$
\cite[Corollary~4.2, p.~18]{LWZ2}.

\begin{theorem}\label{thm:average}
For every definite pair $(N_1,N_2)$, the series
\begin{equation}\label{eq:E-definition}
 E_{2,1}^{(N_1,N_2)}(\tau,z)=
 \sum_{\substack{n,r\in\Z\\4n-r^2\geq0}}
 H^{(N_1,N_2)}(4n-r^2)q^n\zeta^r\in J_{2,1}(N).
\end{equation}
If the $\OO_i$ run through
representatives of the types of orders of level $(N_1,N_2)$, then
\begin{equation}\label{eq:average}
 E_{2,1}^{(N_1,N_2)}
 =
 2^{\omega(N)}\sum_i
 \frac{\vartheta_{\OO_i}}{|\Aut(\OO_i)|}.
\end{equation}
\end{theorem}
\begin{proof}
By \eqref{eq:trace-zero} and \eqref{eq:ternary-input},
\[
 \sum_i\frac{C_{\vartheta_{\OO_i}}(4n-r^2)}
 {|\Aut(\OO_i)|}
 =
 2\sum_{f\in G_{4N,16N^2,N_1}}
 \frac{R_f(4n-r^2)}{|\Aut(f)|}
 =
 2^{-\omega(N)}H^{(N_1,N_2)}(4n-r^2).
\]
This proves \eqref{eq:average} coefficient by coefficient.
Equation~\eqref{eq:lattice-Jacobi} proves modularity. At $D=0$ we obtain
the mass identity
\begin{equation}\label{eq:mass}
 \sum_i\frac1{|\Aut(\OO_i)|}
 =2^{-\omega(N)}H^{(N_1,N_2)}(0).
\end{equation}
\end{proof}

The Jacobi average is Eisenstein. We recall the argument to
distinguish its Hecke action from that of the weight-two series
obtained by restriction.

The normalization of Hecke operators $T(\ell)$ on $J_{2,1}(N)$
in \cite[Proposition~2.2, p.~6492]{BSZ19} gives
\begin{equation}\label{eq:Hecke-J}
 C_{T(\ell)\phi}(D)=C_\phi(\ell^2D)
 +\kr{-D}{\ell}C_\phi(D)+\ell C_\phi(D/\ell^2),
 \qquad \ell\nmid N.
\end{equation}
For a negative discriminant $-D$ and a prime $\ell\nmid N$,
multiplication of $D$ by $\ell^2$ leaves the local factors
at $p\mid N$ unchanged. The classical conductor formula
\cite[Proposition~3.2, p.~6495]{BSZ19} then gives, for every
coprime pair $(N_1,N_2)$,
\begin{equation}\label{eq:H-Hecke}
 H^{(N_1,N_2)}(\ell^2D)+\kr{-D}{\ell}H^{(N_1,N_2)}(D)
 +\ell H^{(N_1,N_2)}(D/\ell^2)
 =(\ell+1)H^{(N_1,N_2)}(D).
\end{equation}
At $D=0$, the identity follows from the constant-term definition
and $\kr{0}{\ell}=0$. For $D>0$, the last term is zero whenever
$-D/\ell^2$ is not an integral discriminant. At $\ell=2$ the
symbol is the Kronecker symbol.
Thus $\phi=E_{2,1}^{(N_1,N_2)}$ satisfies
\begin{equation}\label{eq:trivial-eigen}
 T(\ell)\phi=(\ell+1)\phi
 \qquad\text{for every prime }\ell\nmid N.
\end{equation}
The cusp form exclusion result \cite[Proposition~2.4, pp.~6493--6494]{BSZ19}
does not assume squarefree level and yields
\begin{equation}\label{eq:no-cusp}
 \{\phi\in J_{2,1}^{\cusp}(N):
 T(\ell)\phi=(\ell+1)\phi\text{ for every prime }\ell\nmid N\}
 =\{0\}.
\end{equation}
By self-adjointness of the good Hecke operators in the Petersson
pairing with cusp forms \cite[Section~2]{BSZ19}, the projection
of $\phi$ onto $J_{2,1}^{\cusp}(N)$ satisfies
\eqref{eq:trivial-eigen}. It vanishes by \eqref{eq:no-cusp}.
We shall only need the modularity and the explicit average
\eqref{eq:average} in the calculation that follows.

Setting $z=0$ in \eqref{eq:Jacobi-modular} gives the ordinary
modular transformation law. In a cusp expansion,
$4n-r^2\geq0$ implies $n\geq0$, and equality $n=0$ forces
$r=0$ and discriminant zero. Hence restriction
$\phi(\tau,z)\mapsto\phi(\tau,0)$ sends $J_{2,1}(N)$
to $M_2(N)$ and sends Jacobi cusp forms to elliptic cusp forms
in $S_2(N)$.
The restriction of a Jacobi Eisenstein series can have a nonzero
cuspidal component. We calculate
that component by evaluating the constants at all cusps.

For each prime power $p^v\parallel N$, put
\[
 \epsilon_p=\begin{cases}-1,&p\mid N_1,\\+1,&p\mid N_2,
 \end{cases}\qquad
 \epsilon(c)=\prod_{p\mid N}\epsilon_p^{v_p(c)}\quad(c\mid N).
\]
Then $\epsilon(N)=-1$. The local norm lattice of $\OO_p$ has the form
\begin{equation}\label{eq:res-local-norm}
 q_p(x,y)=
 \begin{cases}
 N_{p}(x)+u_p p^{v}N_{p}(y),&p\mid N_1,\\
 x_1x_2-p^{v}y_1y_2,&p\mid N_2,
 \end{cases}
\end{equation}
where $R_p$ is the unramified quadratic ring and $u_p\in\Z_p^\times$.
The Gram determinant
of the global norm lattice is $N^2$, its level is $N$, and
its theta series is the restriction
\[
 \vartheta_{\OO}(\tau,0)=\sum_{x\in\OO}q^{\nrd(x)},
 \qquad q=e^{2\pi i\tau},
\]
which belongs to $M_2(N)$ with trivial character.

The corresponding restriction of the modified Hurwitz class number average is
\begin{equation}\label{eq:res-S}
 E_{2,1}^{(N_1,N_2)}(\tau,0)
 =\sum_{n\geq0}\left(\sum_{r^2\leq4n}\HN(4n-r^2)\right)q^n.
\end{equation}
The constant term is
\begin{equation}\label{eq:res-constant}
 \HN(0)=\frac{N}{12}
 \prod_{p\mid N_1}(1-p^{-1})\prod_{p\mid N_2}(1+p^{-1})>0.
\end{equation}
Restricting \eqref{eq:average} to $z=0$ gives
\begin{equation}\label{eq:res-average}
 E_{2,1}^{(N_1,N_2)}(\tau,0)
 =2^{\omega(N)}\sum_i
             \frac{\vartheta_{\OO_i}(\tau,0)}{|\Aut(\OO_i)|}
 \in M_2(N),
\end{equation}
where the $\OO_i$ represent the types. At the constant term,
\begin{equation}\label{eq:res-type-mass}
 2^{\omega(N)}\sum_i|\Aut(\OO_i)|^{-1}=\HN(0).
\end{equation}
The remaining calculation determines the Eisenstein projection
explicitly. Aygin's projection method includes the weight-two,
trivial-character case \cite[Section~6, pp.~1247--1248]{Aygin}.
Here the local norm models yield a simple product formula.

\subsection{Constant terms at the cusps and the Eisenstein correction}

If $(a,c)=1$, choose
$\gamma=\left(\begin{smallmatrix}a&b\\c&d\end{smallmatrix}\right)
\in\mathrm{SL}_2(\Z)$ and define
\[
 \CT_{a/c}(f)=\lim_{y\to\infty}(ciy+d)^{-2}f(\gamma(iy)).
\]
Every cusp of $\Gamma_0(N)$ has a representative $a/c$ with
$c\mid N$. Several numerators may occur for the same $c$.
The representative $1/N$ is equivalent to infinity.

\begin{lemma}\label{lem:res-Gauss}
Let $R_p$ be the ring of integers of the unramified quadratic
extension of $\Q_p$. For $j\geq0$ and $p\nmid a$,
\begin{equation}\label{eq:res-Gauss-binary}
 \sum_{x\in R_p/p^jR_p}
 \exp\left(\frac{2\pi i aN_p(x)}{p^j}\right)=(-p)^j.
\end{equation}
For the split binary norm one has
\begin{equation}\label{eq:res-Gauss-split}
 \sum_{x,y\bmod p^j}\exp\left(\frac{2\pi i axy}{p^j}\right)=p^j.
\end{equation}
Both statements hold for $p=2$.
\end{lemma}
\begin{proof}
Denote the left side of \eqref{eq:res-Gauss-binary} by $G_j(a)$.
For $j\geq1$, the norm map on units modulo $p^j$ is surjective,
and each fiber has size $(p+1)p^{j-1}$. At $j=1$, the zero vector
contributes $1$, and every nonzero residue norm has $p+1$ preimages.
Thus
\[
 G_1(a)=1+(p+1)\sum_{t\in\F_p^\times}
                  \exp(2\pi iat/p)=-p.
\]
For $j\geq2$, the sum of the additive character over
$(\Z/p^j\Z)^\times$ is zero, so the unit vectors contribute
zero. The other vectors have the form $x=py$.
Since $N_p(py)=p^2N_p(y)$ and each class in $R_p/p^{j-2}R_p$
has $p^2$ lifts to $R_p/p^{j-1}R_p$, we obtain
\[
 G_j(a)=p^2G_{j-2}(a).
\]
Together with $G_0(a)=1$, this proves \eqref{eq:res-Gauss-binary}.
This proof uses unramified norms and applies unchanged at $2$.
For \eqref{eq:res-Gauss-split}, summation over $y$ gives zero
unless $x\equiv0\pmod{p^j}$, in which case it gives $p^j$.
\end{proof}

\begin{proposition}\label{prop:res-constants}
For every $c\mid N$ and $(a,c)=1$,
\begin{align}
 \CT_{a/c}(\vartheta_{\OO_i}(\tau,0))&=-\frac cN\epsilon(c),
                   \label{eq:res-theta-constant}\\
 \CT_{a/c}(E_{2,1}^{(N_1,N_2)}(\tau,0))&=-\HN(0)\frac cN\epsilon(c).
                   \label{eq:res-A-constant}
\end{align}
In particular, the constants are independent of the type and
of the numerator $a$.
\end{proposition}
\begin{proof}
For an even positive definite rank-four lattice $L$ with
Gram determinant $N^2$, Poisson summation gives
\begin{equation}\label{eq:res-Poisson}
 \CT_{a/c}(\theta_L)
 =-\frac1{Nc^2}\sum_{x\in L/cL}
                 \exp(2\pi iaq_L(x)/c).
\end{equation}
This is also the $k=2$ case of \cite[(9), p.~1229]{Aygin}.
To see the normalization directly, write
\[
 \gamma\tau=\frac ac-\frac1{c(c\tau+d)}
\]
and separate the theta sum into residue classes modulo $cL$.
For $t=-1/(c(c\tau+d))$, the zero-frequency term of
Poisson summation on each class is
$c^{-4}N^{-1}(-it)^{-2}$. After division by
$(c\tau+d)^2$, this becomes $-1/(Nc^2)$.
The other frequencies tend to zero.

When $p^j\parallel c$ and $p^v\parallel N$, we have $j\leq v$.
The second binary summand in \eqref{eq:res-local-norm} vanishes
modulo $p^j$ and supplies $p^{2j}$ free choices.
Lemma~\ref{lem:res-Gauss} therefore gives the local Gauss sum
\[
 p^{2j}(\epsilon_pp)^j=\epsilon_p^jp^{3j}.
\]
The Chinese remainder theorem factors the sum modulo $c$
into these local sums. Its auxiliary unit multipliers do
not affect the answer, again by Lemma~\ref{lem:res-Gauss}.
Consequently it equals $c^3\epsilon(c)$.
Equation \eqref{eq:res-Poisson} proves
\eqref{eq:res-theta-constant}. Now use
\eqref{eq:res-average} and \eqref{eq:res-type-mass}.
At $c=N$, using $\epsilon(N)=-1$ gives $\HN(0)$, in agreement
with the constant at infinity.
\end{proof}

Recall the multiplicative function $\lambda$ on the divisors of $N$, given by $\lambda(1)=1$ and, for $p^{v}\parallel N$,
\begin{equation}\label{eq:res-lambda}
 \lambda(p^j)=
 \begin{cases}
 \epsilon_p^j p^{j-1}(p-\epsilon_p),&1\leq j<v,\\
 (\epsilon_pp)^{v},&j=v.
 \end{cases}
\end{equation}
Thus, on the $N_1$ side the intermediate factors are
$(-1)^jp^{j-1}(p+1)$ and the last factor is $(-p)^{v}$.
On the $N_2$ side they are $p^{j-1}(p-1)$ and $p^{v}$.
The dependence of $\lambda$ on $(N_1,N_2)$ is suppressed.

\begin{lemma}\label{lem:res-lambda}
For $0\leq k\leq v$,
\begin{equation}\label{eq:res-local-transform}
 \sum_{j=0}^{v}\lambda(p^j)p^{-2\max(j-k,0)}
 =(1+\epsilon_p/p)(\epsilon_pp)^k.
\end{equation}
Consequently,
\begin{align}
 \sum_{d\mid N}\lambda(d)&=-12\HN(0),\label{eq:res-lambda-sum}\\
 \sum_{d\mid N}\frac{\lambda(d)}d&=0,\label{eq:res-lambda-holo}\\
 \sum_{d\mid N}\lambda(d)\frac{\gcd(c,d)^2}{d^2}
 &=\frac{12\HN(0)}{N}c\epsilon(c)\qquad(c\mid N).
 \label{eq:res-lambda-cusp}
\end{align}
\end{lemma}
\begin{proof}
Fix $p^v\parallel N$. For $1\leq k\leq v$,
\eqref{eq:res-lambda} telescopes to
\[
 \sum_{j=k}^v\lambda(p^j)p^{2(k-j)}=(\epsilon_p p)^k.
\]
The left side of \eqref{eq:res-local-transform} equals
$1+\epsilon_p/p$ at $k=0$. Its difference between $k$ and
$k-1$ is
\[
 (1-p^{-2})\sum_{j=k}^v\lambda(p^j)p^{2(k-j)}
 =(1+\epsilon_p/p)
       \bigl((\epsilon_p p)^k-(\epsilon_p p)^{k-1}\bigr).
\]
This proves \eqref{eq:res-local-transform} by induction.
Multiplication over $p\mid N$ gives \eqref{eq:res-lambda-cusp}.
At $c=N$ it gives \eqref{eq:res-lambda-sum}.

There is at least one $p\mid N_1$ for which $v$ is odd.
For this prime,
\[
 \sum_{j=0}^{v}\frac{\lambda(p^j)}{p^j}
 =1+(1+1/p)\sum_{j=1}^{v-1}(-1)^j+(-1)^{v}=0.
\]
The product of the corresponding local sums is
\eqref{eq:res-lambda-holo}.
\end{proof}

We use $E_2(\tau)=1-24\sum_{n\geq1}\sigma_1(n)q^n$ and set
$\sigma_1(x)=0$ for $x$ outside the positive integers. For $d>1$,
the completion $E_2^*(\tau)=E_2(\tau)-3/(\pi\operatorname{Im}\tau)$
shows that the nonholomorphic terms cancel in $E_2(\tau)-dE_2(d\tau)$.
This combination belongs to $M_2^{\Eis}(d)$
\cite[Theorems~5.8 and~5.9, p.~88]{Stein}.
The Eisenstein correction is
\begin{equation}\label{eq:res-B}
 -\frac1{12}\sum_{d\mid N}\lambda(d)E_2(d\tau).
\end{equation}

\subsection{The cusp form and the complete vanishing criterion}

\begin{theorem}\label{thm:res-main}
The form in \eqref{eq:res-B} is the
Eisenstein component of $E_{2,1}^{(N_1,N_2)}(\tau,0)$.
In particular,
\begin{equation}\label{eq:res-F}
 \begin{aligned}
 F_{N_1,N_2}(\tau)&=\sum_{n\geq1}b(n)q^n\in S_2(N),\\
 b(n)&=\sum_{r^2\leq4n}\HN(4n-r^2)
       -2\sum_{d\mid\gcd(n,N)}\lambda(d)\sigma_1(n/d)
       \qquad(n\geq1).
 \end{aligned}
\end{equation}
Thus $F_{N_1,N_2}$ is the cuspidal part of
$E_{2,1}^{(N_1,N_2)}(\tau,0)$.
\end{theorem}
\begin{proof}

Equation \eqref{eq:res-lambda-holo} yields
\begin{equation}\label{eq:res-B-basis}
 -\frac1{12}\sum_{d\mid N}\lambda(d)E_2(d\tau)
 =\frac1{12}\sum_{\substack{d\mid N\\d>1}}
 \frac{\lambda(d)}d\bigl(E_2(\tau)-dE_2(d\tau)\bigr).
\end{equation}
Each term is a holomorphic weight-two Eisenstein series
of level dividing $N$. Thus the correction in
\eqref{eq:res-B} belongs to $M_2^{\Eis}(N)$.

The constant of $E_2(d\tau)$ at $a/c$, interpreted by its
weight-two slash limit, is $\gcd(c,d)^2/d^2$.
We compute this limit using the completion $E_2^*$.
If $g=\gcd(c,d)$, factoring
$\left(\begin{smallmatrix}d&0\\0&1\end{smallmatrix}\right)\gamma$
as an integral unimodular matrix times an upper triangular
matrix with diagonal entries $g,d/g$ gives
\[
 (E_2^*(d\,\cdot)|_2\gamma)(\tau)
 =\frac{g^2}{d^2}E_2^*\left(\frac{g^2}{d}\tau+\xi\right)
\]
for a rational $\xi$. The nonholomorphic term has zero slash
limit, which proves the assertion.
It follows from \eqref{eq:res-lambda-cusp} that
the constant of the correction at $a/c$ is
\[
 -\frac1{12}\sum_{d\mid N}\lambda(d)\frac{\gcd(c,d)^2}{d^2}
 =-\HN(0)\frac cN\epsilon(c).
\]
By Proposition~\ref{prop:res-constants}, this is the constant
of $E_{2,1}^{(N_1,N_2)}(\tau,0)$ at every cusp. Their difference is
therefore cuspidal. Equation \eqref{eq:res-lambda-sum} cancels
the constant at infinity, and expansion of \eqref{eq:res-B}
gives exactly \eqref{eq:res-F}. Uniqueness of the Eisenstein--cusp
decomposition proves the first assertion.
\end{proof}

Throughout the rest of the paper,
$b(n)=[q^n]F_{N_1,N_2}$ denotes these rational coefficients.
We set $b(x)=0$ when $x$ is not a positive integer.

To determine when $F_{N_1,N_2}$ vanishes, write $h_{N_1,N_2}$ for the locally principal right ideal class number of $\OO$.

The class-to-type orbit calculation in
\cite[Lemma~3.7 and Proposition~3.8, pp.~15--17]{LWZ2}
gives
\begin{equation}\label{eq:res-h-type}
 h_{N_1,N_2}=2^{\omega(N)-1}\sum_i
             \frac{|\OO_i^\times|}{|\Aut(\OO_i)|}.
\end{equation}
Indeed the local normalizer quotient modulo units and the center
has order two at every prime dividing $N$. Its global action
on the ideal class set has the types as orbits, and the stabilizer
at $\OO_i$ has order $2|\Aut(\OO_i)|/|\OO_i^\times|$.
This proves the displayed identity by orbit--stabilizer.
Elements of norm one in a definite order are exactly its units.
Taking the coefficient of $q$ in \eqref{eq:res-average} therefore gives
\begin{equation}\label{eq:res-S1-class}
 \sum_{r^2\leq4}\HN(4-r^2)=2h_{N_1,N_2}.
\end{equation}
Since $\lambda(1)=1$, and $r=0,\pm1,\pm2$ are the possibilities
in this sum, we obtain
\begin{equation}\label{eq:res-F1-class}
 b(1)=2(h_{N_1,N_2}-1)
 =2\HN(0)+2\HN(3)+\HN(4)-2.
\end{equation}

\begin{lemma}\label{lem:res-genus-one}
If $h_{N_1,N_2}=1$, the genus of the quaternary norm
lattice $(\OO,\nrd)$ consists of one isometry class.
\end{lemma}
\begin{proof}
Let $L$ be a lattice in this genus. By the local-global
theorem, its rational quadratic space can be identified
with $(Q,\nrd)$. Since $x\mapsto\bar x$ preserves $\OO$
and has determinant $-1$, the local isometries may be
chosen proper. A proper isometry of a quaternion norm space has the form
\[
 x\longmapsto axb^{-1},\qquad \nrd(a)=\nrd(b).
\]
Indeed, reflection in the hyperplane perpendicular to a vector
$v$ of nonzero norm is
$x\mapsto x-\trd(x\bar v)v/\nrd(v)=-v\bar x(\bar v)^{-1}$.
The Cartan--Dieudonn\'e theorem expresses a proper isometry
as an even product of these reflections.
Thus, for each prime $p$, choose $a_p,b_p\in Q_p^\times$
such that
\[
 L_p=a_p\OO_p b_p^{-1},\qquad \nrd(a_p)=\nrd(b_p).
\]
We may take $a_p=b_p=1$ at all but finitely many primes.
Let $I,J$ be the locally principal right ideals with
$I_p=a_p\OO_p$ and $J_p=b_p\OO_p$. Such lattices
exist because these local data agree with $\OO_p$
outside a finite set of primes.

Since $h_{N_1,N_2}=1$, write $I=\alpha\OO$ and
$J=\beta\OO$ with $\alpha,\beta\in Q^\times$.
Then $a_p=\alpha u_p$ and $b_p=\beta v_p$ for units
$u_p,v_p\in\OO_p^\times$. The equality of local norms gives
\[
 \frac{\nrd(\alpha)}{\nrd(\beta)}
 =\frac{\nrd(v_p)}{\nrd(u_p)}\in\Z_p^\times
 \qquad\text{for every }p.
\]
The left side is a positive rational number, so it is $1$.
Moreover $L_p=\alpha\OO_p\beta^{-1}$ for every $p$,
hence $L=\alpha\OO\beta^{-1}$.
The map $x\mapsto\alpha x\beta^{-1}$ is therefore a
rational isometry taking $\OO$ to $L$.
\end{proof}

\begin{theorem}\label{thm:res-zero}
For a definite pair we have
\[
 F_{N_1,N_2}=0\Longleftrightarrow
 h_{N_1,N_2}=1\Longleftrightarrow
 b(1)=0\Longleftrightarrow
 2\HN(0)+2\HN(3)+\HN(4)=2.
\]
If these conditions fail, $F_{N_1,N_2}$ is a nonzero
cusp form whose first coefficient is the positive
integer $2(h_{N_1,N_2}-1)$.
\end{theorem}
\begin{proof}
Equation~\eqref{eq:res-F1-class} proves the equivalence
of the last three conditions and the implication from
the first condition to each of them.
Suppose now that $h_{N_1,N_2}=1$. There is then only one
order type, and \eqref{eq:res-average} becomes
\[
 E_{2,1}^{(N_1,N_2)}(\tau,0)=\HN(0)\vartheta_{\OO}(\tau,0).
\]
By Lemma~\ref{lem:res-genus-one}, $\vartheta_{\OO}(\tau,0)$
equals its weighted genus theta series. By Siegel's genus theorem,
the degree-one genus theta series of a positive definite rank-four
lattice is Eisenstein \cite[Section~6]{KS}. Hence
$E_{2,1}^{(N_1,N_2)}(\tau,0)$ is Eisenstein. Its cuspidal part
is $F_{N_1,N_2}$ by Theorem~\ref{thm:res-main}, so $F_{N_1,N_2}=0$.
The last statement follows again from
\eqref{eq:res-F1-class} and the integrality of the ideal class number.
\end{proof}

In particular, vanishing gives the Hurwitz class number sum identity
\begin{equation}\label{eq:res-identity}
 \sum_{r^2\leq4n}\HN(4n-r^2)
 =2\sum_{d\mid\gcd(n,N)}\lambda(d)\sigma_1(n/d)
 \qquad(n\geq1).
\end{equation}

Brzezi\'nski discusses the class-number-one classification for definite
quaternion orders in \cite[Theorem, p.~95]{Brz95} and
\cite[Examples~3.3(a), footnote~1, p.~280]{Brz98}. For our family,
the three values in \eqref{eq:res-F1-class} give a direct enumeration.

\begin{corollary}\label{thm:res-list}
The complete list of definite pairs for which $F_{N_1,N_2}=0$ is
\begin{equation}\label{eq:class-number-one-pairs}
\begin{gathered}
 (2,1),\ (3,1),\ (5,1),\ (2,3),\ (3,2),\ (7,1),\ (8,1),\ (2,5),\\
 (5,2),\ (3,4),\ (12,1),\ (13,1),\ (2,9),\ (18,1),\ (2,11),\ (28,1).
\end{gathered}
\end{equation}
\end{corollary}
\begin{proof}
We evaluate the criterion in Theorem~\ref{thm:res-zero}
directly for the present parameter family.
Both $\HN(3)$ and $\HN(4)$ are nonnegative by the theta average.
Consequently
\eqref{eq:res-F1-class} shows that $F_{N_1,N_2}=0$ implies
$\HN(0)\leq1$, or equivalently
\begin{equation}\label{eq:res-small-mass}
 12\HN(0)=\prod_{p^a\parallel N_1}p^{a-1}(p-1)
          \prod_{p^a\parallel N_2}p^{a-1}(p+1)\leq12.
\end{equation}
For $p\mid N_1$ this restricts $p$ to $2,3,5,7,11,13$,
with exponent at most $4$ at $2$, at most $2$ at $3$, and
at most $1$ otherwise. For $p\mid N_2$ it restricts $p$ to
$2,3,5,7,11$, with exponent at most $3$ at $2$, at most $2$
at $3$, and at most $1$ otherwise.

Combining this finite list with coprimality, the definite
parity condition, and \eqref{eq:res-small-mass} leaves exactly
the sixteen pairs in \eqref{eq:class-number-one-pairs} and the six further pairs
\[
 (2,7),\ (3,5),\ (11,1),\ (20,1),\ (30,1),\ (42,1).
\]
For $D=3,4$ the conductor square in \eqref{eq:def-H} is $1$.
At $p^v\parallel N$ the factor is $1+\epsilon_p\kr{-D}{p}$
unless $v\ge2$ and $p\mid D$, in which case it is zero.
Using $H(3)=1/3$ and $H(4)=1/2$, substitution gives
\[
 h_{N_1,N_2}=\HN(0)+\HN(3)+\tfrac12\HN(4)
 =\begin{cases}
 1,&\text{for the sixteen listed pairs},\\
 2,&\text{for the six further pairs}.
 \end{cases}
\]
For instance, at $(28,1)$ the values at $0,3,4$ are $1,0,0$,
respectively, so $F_{28,1}=0$. Outside the list of candidates
$\HN(0)>1$, which completes the proof.
\end{proof}

\section{Newform components and the factor \texorpdfstring{$2$}{2}}\label{sec:coverage}
\subsection{Newforms of primitive level \texorpdfstring{$N$}{N}}

Fix a definite pair $(N_1,N_2)$ of product $N$, and write
$F=F_{N_1,N_2}$ as in \eqref{eq:res-F}. For a normalized newform
$f$ of primitive level $M\mid N$, its component in $F$ is the sum
of the terms belonging to the translates $f(d\tau)$ with $d\mid N/M$.
When $M=N$, only $d=1$ occurs. To prove
Theorem~\ref{thm:newform-coverage}, it therefore suffices to show
that the coefficient of $f(\tau)$ in $F$ is $2$ for every
$f\in\mathcal S_N^{\mathrm{new}}$.

\begin{corollary}[Pairs with the same product]
\label{cor:same-level-oldform-difference}
If $(N_1,N_2)$ and $(N_1',N_2')$ are definite coprime pairs with
$N_1N_2=N_1'N_2'=N$, then
\begin{equation}\label{eq:same-level-oldform-difference}
 F_{N_1,N_2}-F_{N_1',N_2'}\in S_2^{\mathrm{old}}(N).
\end{equation}
Here the oldspace is spanned by $f(d\tau)$ with $f$ a normalized
newform of primitive level $M<N$, $M\mid N$, and $d\mid N/M$.
\end{corollary}
\begin{proof}
By Theorem~\ref{thm:newform-coverage}, the two forms have the
same component $2f$ for each normalized newform of primitive
level $N$. Their difference therefore has zero newspace projection
and belongs to $S_2^{\mathrm{old}}(N)$.
\end{proof}

\subsection{Normalization of the Brandt trace}\label{subsec:brandt-trace}

We first identify the coefficient of the newform in terms
of the dimension of a space of invariant vectors.
For the description of the ideal-class space as a space of
quaternionic modular forms, see \cite[Remark~41.2.15, p.~754]{Voi21}.

Let $Q$ be the quaternion algebra and let $\OO$ be an order
of the definite pair $(N_1,N_2)$. Write
$\operatorname{Cl}(\OO)=\{[I_1],\ldots,[I_h]\}$ for the set
of locally principal right ideal classes of $\OO$. We work with
the space of complex-valued functions on these classes,
\[
  V=\bigl\{\phi:\operatorname{Cl}(\OO)\longrightarrow\mathbb{C}\bigr\}
  \;\cong\;\mathbb{C}^h,\qquad
  \phi\longmapsto
  \bigl(\phi([I_1]),\ldots,\phi([I_h])\bigr).
\]
In these coordinates, the constant function $\mathbf{1}$
is the vector $(1,\ldots,1)$.

To interpret $V$ as a space of automorphic forms, recall the
ideal-class description
\[
  \operatorname{Cl}(\OO)
  \cong Q^\times\backslash\widehat{Q}^{\times}/\widehat{\OO}^{\times},
  \qquad \widehat{Q}=Q\otimes_{\Q}\mathbb{A}_f.
\]
Thus a function on the ideal classes is equivalently a function
on $\widehat{Q}^{\times}$ that is left invariant under $Q^\times$
and right invariant under $\widehat{\OO}^{\times}$. Extending
such a function to $(Q\otimes_{\Q}\mathbb{A})^\times$ by making
it independent of the infinite component identifies $V$ with
the space of automorphic forms of this level and trivial
infinite component.

Every finite central idele can be written as $au$ with
$a\in\Q_{>0}$ and $u\in\widehat{\Z}^{\times}\subseteq
\widehat{\OO}^{\times}$. Since $a$ is central, left invariance
under $Q^\times$ and right invariance under $\widehat{\OO}^{\times}$
show that $au$ acts trivially on $V$. The infinite component
is also trivial, so every representation contributing to $V$
has trivial central character.

Choose representatives $I_i$ of the right ideal classes and set
$u_i=|\OO_l(I_i)^\times|$, where $\OO_l(I_i)$ is the left
order of $I_i$. For an ideal $I$, write $\nrd(I)$ for the
positive generator of its reduced norm ideal. For each $n\geq1$,
let $B(n)_{ij}$ count locally principal right ideals
$J\subseteq I_i$ of class $[I_j]$ and norm
$\nrd(J)=n\nrd(I_i)$. This is the matrix acting on column
vectors of values of functions on the class set. In Voight's
convention the two indices are interchanged
\cite[Definition~41.2.4 and (41.2.6), pp.~751--752]{Voi21}.
In particular, $B(1)=I$. For $(n,N)=1$ the constant function has
eigenvalue $\sigma_1(n)$
\cite[Proposition~41.3.1(a), p.~754]{Voi21}.
At $\ell^r\parallel n$, the local factor is the count
$1+\ell+\cdots+\ell^r$ for a split maximal order
\cite[Proposition~2.1(a), p.~276]{Brz98}.

Equip $V$ with the inner product
\[
 \langle\phi,\psi\rangle
 =\sum_{i=1}^h
    \frac{\phi([I_i])\overline{\psi([I_i])}}{u_i}.
\]
With our convention for the two indices, the weighted symmetry
of the Brandt matrices reads
\[
 \frac{B(n)_{ij}}{u_i}=\frac{B(n)_{ji}}{u_j}
 \qquad ((n,N)=1)
\]
\cite[Proposition~41.4.3, p.~758]{Voi21}. Hence $B(n)$ is
self-adjoint for this inner product. Since it preserves the
constant line, it also preserves $(\C\mathbf{1})^\perp$.

The matrix of norm theta series is
\[
 \Theta_{ij}(\tau)
 =\frac{1}{u_j}\sum_{\substack{\alpha\in Q\\\alpha I_j\subseteq I_i}}
     q^{\nrd(\alpha)\nrd(I_j)/\nrd(I_i)}.
\]
For $\alpha\ne0$, each $J=\alpha I_j$ arises from exactly $u_j$
generators, by right multiplication by $\OO_l(I_j)^\times$.
Thus the coefficient of $q^n$ is $B(n)$ for every $n\geq1$,
by \cite[Lemma~41.2.7(c) and its proof, pp.~752--753]{Voi21}.
Here $u_j=2[\OO_l(I_j)^\times:\{\pm1\}]$, the denominator
$2w_j$ in that counting convention with our indices.
On the diagonal the lattice is the left order itself, so
\[
 \Theta_{ii}(\tau)
 =\frac{\vartheta_{\OO_l(I_i)}(\tau,0)}{u_i}.
\]

The class-to-type calculation underlying
\eqref{eq:res-h-type} gives the size of each fiber
\cite[proof of Proposition~3.8, pp.~16--17]{LWZ2}. For each
order type $\OO_i$ this yields
\[
 \#\{[I]:\OO_l(I)\simeq\OO_i\}
 =2^{\omega(N)-1}
       \frac{|\OO_i^\times|}{|\Aut(\OO_i)|}.
\]
Substituting this into \eqref{eq:res-average} yields the
identity of entire theta series
\begin{equation}\label{eq:coverage-theta-trace}
 E_{2,1}^{(N_1,N_2)}(\tau,0)
 =2\sum_{[I]}
       \frac{\vartheta_{\OO_l(I)}(\tau,0)}
            {|\OO_l(I)^\times|}
 =2\operatorname{Tr}\Theta(\tau).
\end{equation}
In particular, its coefficient at $q$ is $2\dim V=2h_{N_1,N_2}$,
in agreement with \eqref{eq:res-S1-class}. For squarefree $N$,
the coefficients give the Eichler-order Brandt trace formula
\cite[Corollary~1.1, pre-proof p.~4]{LSZ22}. Its maximal-order
case is \cite[Corollary~1.1, p.~6490]{BSZ19}.

For $(n,N)=1$ the Eisenstein term in \eqref{eq:res-F} is
$2\sigma_1(n)$. This is twice the eigenvalue on the constant
line, so \eqref{eq:coverage-theta-trace} gives
\[
 b(n)=2\operatorname{Tr}(B(n)\mid V)-2\sigma_1(n)
     =2\operatorname{Tr}\bigl(B(n)\mid(\C\mathbf{1})^\perp\bigr).
\]

Let $\pi^Q$ be an automorphic representation contributing to
$(\mathbb{C}\mathbf{1})^\perp$. By the global Jacquet--Langlands
correspondence, its transfer to $\mathrm{GL}_2$ belongs to the
discrete spectrum
\cite[Theorem~18.1(a), p.~1159]{BadulescuRenard2010}.
Suppose that this transfer is not cuspidal. It must then belong
to the residual spectrum, whose representations are precisely the
characters $\xi\circ\det$, with $\xi$ a Hecke character of $\Q$
\cite[Section~18, p.~1160]{BadulescuRenard2010}. The corresponding
representation on the quaternionic side is the one-dimensional
character $\xi\circ\nrd$.

We now show that the level and infinite-component conditions
defining $V$ force $\xi$ to be trivial. Since $\xi\circ\nrd$
contributes to $V$, it is trivial on $\widehat{\OO}^{\times}$.
At every finite prime $q$ we have
\[
  \nrd(\OO_q^\times)=\Z_q^\times.
\]
Indeed, for $q\mid N_1$, the order $\OO_q$ contains the integers
of the unramified quadratic extension of $\Q_q$, whose unit norm
maps onto $\Z_q^\times$. For $q\nmid N_1$, the Eichler order
contains $\operatorname{diag}(u,1)$ for every $u\in\Z_q^\times$,
and this matrix has reduced norm $u$. It follows that $\xi$ is
trivial on $\widehat{\Z}^{\times}$. At infinity, the trivial
action of $Q_\infty^\times$ on $V$ and the equality
$\nrd(Q_\infty^\times)=\mathbb{R}_{>0}$ imply that $\xi$ is
trivial on $\mathbb{R}_{>0}$ as well. Finally, $\xi$ is trivial
on $\Q^\times$ because it is a Hecke character. Since
\[
  \mathbb{A}_{\Q}^{\times}
  =\Q^\times\,\widehat{\Z}^{\times}\,\mathbb{R}_{>0},
\]
we conclude that $\xi=1$.

Thus $\pi^Q$ is the trivial representation. Its contribution to
$V$ is the line spanned by the constant function
$g\mapsto 1$. This contradicts our choice of $\pi^Q$, since
$(\mathbb{C}\mathbf{1})^\perp$ contains no nonzero constant
function. Hence every automorphic representation contributing to
$(\mathbb{C}\mathbf{1})^\perp$ has cuspidal transfer. We write
$V_{\mathrm{cusp}}=(\mathbb{C}\mathbf{1})^\perp$. The transfer
has weight two at infinity and is unramified at every finite
prime outside $N$, where the level group is maximal compact.

For each normalized newform $f$ occurring in the transfer of
$V_{\mathrm{cusp}}$, let $\pi_f^Q$ be the automorphic
representation on the quaternionic side corresponding to $f$
under the global Jacquet--Langlands correspondence
\cite[Theorem~18.1(a), p.~1159]{BadulescuRenard2010}.
Write $(\pi_f^Q)_{\mathrm{fin}}$ for its finite part.

By global multiplicity one
\cite[Theorem~18.1(b), p.~1159]{BadulescuRenard2010},
$\pi_f^Q$ occurs once in the discrete automorphic spectrum.
Since the functions in $V$ are right invariant under
$\widehat{\OO}^{\times}$ and have trivial infinite component,
$\pi_f^Q$ contributes one copy of the fixed-vector space
\[
  \bigl((\pi_f^Q)_{\mathrm{fin}}\bigr)^{\widehat{\OO}^{\times}}
  =
  \bigl\{v\in(\pi_f^Q)_{\mathrm{fin}} :
    (\pi_f^Q)_{\mathrm{fin}}(u)v=v
    \ \text{for every } u\in \widehat{\OO}^{\times}\bigr\}
\]
to $V_{\mathrm{cusp}}$. Denote its dimension by
\[
  m_f=\dim_{\mathbb{C}}\bigl((\pi_f^Q)_{\mathrm{fin}}\bigr)^{\widehat{\OO}^{\times}}.
\]

For clarity, consider the normalization of $B(n)$ on this space
when $(n,N)=1$. At $\ell\nmid N$ let $K=\mathrm{GL}_2(\Z_\ell)$
have volume one. A subideal of relative norm $\ell^r$ at the
split maximal order is specified by an integral matrix of
determinant valuation $r$, modulo right multiplication by $K$.
Indeed its columns span the corresponding sublattice of
$\Z_\ell^2$. Representatives for the right $K$-action are
\[
 \begin{pmatrix}\ell^{r-i}&b\\0&\ell^i\end{pmatrix},
 \qquad 0\leq i\leq r,\qquad b\bmod\ell^{r-i}.
\]
The sum of right translations gives $B(\ell^r)$ in our column
convention. On constants the count is $\sigma_1(\ell^r)$.
Let $\alpha,\beta$ be the unramified parameters in unitary
normalization, so $\alpha\beta=1$ and
$\ell^{1/2}(\alpha+\beta)=a_\ell(f)$. The normalized spherical
vector in the induced model takes the value
$\ell^{-(r-2i)/2}\alpha^{r-i}\beta^i$ on the displayed matrix
when its value at the identity is one. Summing over $b$ gives
the eigenvalue $\ell^{r/2}\sum_{i=0}^r\alpha^{r-i}\beta^i$.
The generating function of these eigenvalues is
\[
 (1-a_\ell(f)X+\ell X^2)^{-1}.
\]
Thus the scalar is $a_{\ell^r}(f)$, including the contributions
of matrices divisible by $\ell$. The choices at distinct primes
are independent, so $B(n)$ has scalar $a_n(f)$ at every good
index. It follows that its trace on this $m_f$-dimensional
space is $m_f a_n(f)$. Summing over $f$ gives
\begin{equation}\label{eq:coverage-Brandt-trace}
  b(n)=2\operatorname{Tr}(B(n)\mid V_{\mathrm{cusp}})
      =2\sum_f m_f a_n(f),\qquad (n,N)=1,
\end{equation}
where distinct Galois conjugates of a newform are counted
separately.

We now determine the coefficient of each normalized newform
$f(\tau)$ in $F=F_{N_1,N_2}$. Write the newform decomposition as
\[
  F(\tau)=\sum_f\sum_{d\mid N/M_f}\gamma_{f,d}\,f(d\tau),
\]
where $f$ runs over normalized newforms of primitive level
$M_f\mid N$. Thus $\gamma_{f,1}$ is the coefficient of $f(\tau)$
itself. If $d>1$, every exponent in $f(d\tau)$ is divisible by
$d$. Since $d\mid N$, such a term contributes nothing to $[q^n]F$
when $(n,N)=1$. Hence
\[
  b(n)=\sum_f\gamma_{f,1}\,a_n(f),\qquad (n,N)=1.
\]

To compare with \eqref{eq:coverage-Brandt-trace}, take the union
of the two sets of newforms, assigning zero to absent terms.
All these forms are unramified outside $N$. We have
\[
  \sum_f(\gamma_{f,1}-2m_f)\,a_n(f)=0
  \qquad\text{for every } n\geq 1 \text{ with } (n,N)=1.
\]

Fix one such newform $f$. By strong multiplicity one and
uniqueness of the normalized newform at its conductor
\cite[Theorems~2 and~4, pp.~307 and~313]{Casselman}, for each
$g\ne f$ there is a prime $p_g\nmid N$ such that
$a_{p_g}(f)\ne a_{p_g}(g)$. The operator
\[
  \prod_{g\ne f}
  \frac{T_{p_g}-a_{p_g}(g)\,\mathrm{Id}}
       {a_{p_g}(f)-a_{p_g}(g)}
\]
therefore acts as the identity on $f$ and as zero on every other
newform in the sum. By the Hecke multiplication relations, this
operator is a linear combination of operators $T_n$ with
$(n,N)=1$. Taking the same linear combination of the preceding
identities leaves only the term indexed by $f$, and we obtain
\[
  \gamma_{f,1}=2m_f.
\]
In particular,
\begin{equation}\label{eq:coverage-positive-contribution}
  m_f>0 \quad\Longrightarrow\quad
  f(\tau)\text{ occurs in }F_{N_1,N_2}
  \text{ with coefficient }2m_f.
\end{equation}

\subsection{Local fixed spaces and multiplicity one}\label{subsec:coverage-fixed}

The comparison at good indices determines the coefficient of
$f(\tau)$, without determining the coefficients of $f(d\tau)$
for $d>1$. At primitive level $N$ only $d=1$ occurs.
We now suppose that $v_p(N_1)$ is
odd for every $p\mid N_1$, and let $f$ be a normalized newform
of primitive level $N=N_1N_2$ and trivial character. We shall
show that $f$ admits a quaternionic transfer $\pi_f^Q$ and that
$m_f=1$.

If $f$ admits a quaternionic transfer $\pi_f^Q$, write
$\pi_{f,p}^Q$ for its local component at $p$. The restricted
tensor product decomposition of $(\pi_f^Q)_{\mathrm{fin}}$ and
the equality $\widehat{\OO}^{\times}=\prod_p\OO_p^\times$ give
\[
  m_f
  =\dim_{\mathbb C}
    \bigl((\pi_f^Q)_{\mathrm{fin}}\bigr)^{\widehat{\OO}^{\times}}
  =\prod_{p<\infty}
    \dim_{\mathbb C}(\pi_{f,p}^Q)^{\OO_p^\times}.
\]
At a split prime, the required dimension follows from the
newvector theorem. We begin with the ramified primes $p\mid N_1$,
where we must show that the local component of $f$ admits a
transfer to the quaternion division algebra and that its transfer
has a one-dimensional $\OO_p^\times$-fixed space.

Fix a prime $p\mid N_1$. Since $v_p(N_1)$ is odd,
$D=Q\otimes_{\Q}\Q_p$ is the quaternion division algebra over
$\Q_p$. Let $\OO_D$ be its maximal order and $\mathfrak P_D$
its maximal two-sided ideal. Write $K_p=\operatorname{Frac}(R_p)$
for the unramified quadratic extension embedded in $D$ as in
Definition~\ref{def:order-level}. Its associated quadratic
character is $\eta(x)=(-1)^{v_p(x)}$ for $x\in\Q_p^\times$.

Let $\pi$ be a discrete-series representation of
$\mathrm{GL}_2(\Q_p)$ with trivial central character and conductor
exponent $a(\pi)$, and let $\rho$ be its local Jacquet--Langlands
transfer to $D^\times$
\cite[Chapter~III, Theorem~15.1]{JacquetLanglands}.
We first compute $\dim\rho^{K_p^\times}$. Since
$K_p^\times=\Q_p^\times R_p^\times$ and the center acts trivially,
we have $\rho^{K_p^\times}=\rho^{R_p^\times}$.
When $a(\pi)=v_p(N_1)$ is odd, we shall use the conductor formula
and the structure of the local order $\OO_p$ to prove that
\[
  \rho^{\OO_p^\times}=\rho^{R_p^\times}=\rho^{K_p^\times}.
\]

We use the
unitary normalization and write $\epsilon(1/2,\pi)$ for the local
epsilon factor with respect to an additive character of $\Q_p$
that is trivial on $\Z_p$ and nontrivial on $p^{-1}\Z_p$.

For the trivial character of $K_p^\times$, the toric multiplicities
on the split side $\mathrm{GL}_2(\Q_p)$ and on the division side
$D^\times$ sum to one \cite[Section~3, p.~1297]{Tunnell}.
Since the center acts trivially, the action of $K_p^\times$ on
$\rho$ factors through the compact group $K_p^\times/\Q_p^\times$.
Averaging over this group projects onto the fixed vectors, so the
multiplicity of the trivial character on the division side is
$\dim\rho^{K_p^\times}$. We obtain this dimension by subtracting
the split-side multiplicity from one. Saito's formula for the
split side applies also at $p=2$
\cite[Section~1, Theorem, p.~99]{Saito}. In this formula, the
trivial character of the Weil group of $K_p$ induces
$1\oplus\eta$ on the Weil group of $\Q_p$, and $\eta(-1)=1$
because $\eta$ is unramified
\cite[(1.1.2) and the remark preceding Proposition~1.6,
pp.~1280 and~1282]{Tunnell}. We thus obtain
\begin{equation}\label{eq:coverage-toric-sign}
  \dim\rho^{K_p^\times}
  =\frac{1-\epsilon(1/2,\pi)\,
              \epsilon(1/2,\pi\otimes\eta)}{2}.
\end{equation}

It remains to compute the product of the two epsilon factors.
The local Langlands parameter of $\pi$ has conductor exponent
$a(\pi)$ \cite[Section~2, p.~1285]{Tunnell}. Since $\eta$ is
unramified and $\eta(p)=-1$, the unramified-twist formula gives
\[
  \epsilon(1/2,\pi\otimes\eta)
  =(-1)^{a(\pi)}\epsilon(1/2,\pi)
\]
\cite[(1.1.5), p.~1280]{Tunnell}. Moreover, $\pi$ is self-dual
with trivial central character, so $\epsilon(1/2,\pi)^2=1$
\cite[(1.1.6), p.~1280]{Tunnell}. Hence
\[
  \epsilon(1/2,\pi)\,\epsilon(1/2,\pi\otimes\eta)
  =(-1)^{a(\pi)}\epsilon(1/2,\pi)^2
  =(-1)^{a(\pi)}.
\]
Substituting into \eqref{eq:coverage-toric-sign}, we conclude that
\begin{equation}\label{eq:coverage-toric-parity}
  \dim\rho^{K_p^\times}
  =\frac{1-(-1)^{a(\pi)}}{2}
  =
  \begin{cases}
    1, & \text{if $a(\pi)$ is odd},\\
    0, & \text{if $a(\pi)$ is even}.
  \end{cases}
\end{equation}

Now take $\pi=\pi_{f,p}$ and write $a(\pi)=v_p(N_1)=2u+1$.
We first check that $\pi$ admits a local transfer to $D^\times$.
Since its central character is trivial, a principal series would
have inducing characters $\chi$ and $\chi^{-1}$ and hence even
conductor exponent $2a(\chi)$. A ramified Steinberg twist also
has conductor exponent $2a(\chi)$
\cite[(26.1.1), p.~162]{BushnellHenniart}, while an unramified
Steinberg twist has conductor exponent one \cite[p.~306]{Casselman}.
A supercuspidal representation has conductor exponent at least two
\cite[Sections~24.3 and~25.2, pp.~149--150 and~159]{BushnellHenniart}.
Thus $\pi$ is supercuspidal if $u\geq1$ and an unramified
Steinberg twist if $u=0$. In either case it is discrete series.

Let $\rho$ be its local transfer. Since $R_p^\times\subseteq\OO_p^\times$,
the preceding toric calculation gives
\[
 \dim\rho^{\OO_p^\times}
 \leq \dim\rho^{R_p^\times}
 =\dim\rho^{K_p^\times}=1.
\]
It remains to show that $\OO_p^\times$ fixes a nonzero vector.

Suppose first that $u\geq1$, and choose a nonzero vector
$v\in\rho^{R_p^\times}$. By Definition~\ref{def:order-level},
the local order is $\OO_p=R_p+p^u\OO_D$. Its unit group is
\[
  \OO_p^\times=R_p^\times(1+p^u\OO_D).
\]
Indeed, write $g\in\OO_p^\times$ as $g=t+p^u x$ with $t\in R_p$
and $x\in\OO_D$. If $t\in pR_p$, then $g\in p\OO_D$, which is
impossible for a unit. Thus $t\in R_p^\times$, and
$g=t(1+p^u t^{-1}x)$. Conversely, both factors lie in
$\OO_p^\times$, since the inverse of an element of
$1+p^u\OO_D$ again belongs to $1+p^u\OO_D$.

The first factor $R_p^\times$ fixes $v$ by construction.
For the second factor, we use the conductor of $\pi$.
We index the principal unit groups by $1+\mathfrak P_D^j$ for
$j\geq1$. Since $\pi$ is supercuspidal, the conductor relation
for its transfer gives trivial action of $\rho$ on
$1+\mathfrak P_D^{a(\pi)-1}$
\cite[proof of Lemma~3.1, p.~1298]{Tunnell}. Now
$a(\pi)-1=2u$ and $\mathfrak P_D^2=p\OO_D$, so
\[
  1+\mathfrak P_D^{a(\pi)-1}=1+p^u\OO_D.
\]
Thus the second factor also fixes $v$. We have found a nonzero
vector in $\rho^{\OO_p^\times}$, and the preceding upper bound
gives $\dim\rho^{\OO_p^\times}=1$.

Suppose now that $u=0$. Then $\OO_p=\OO_D$ and
$\pi=\chi\operatorname{St}$ with $\chi$ unramified. Its
Jacquet--Langlands transfer is the one-dimensional character
$\rho=\chi\circ\nrd$
\cite[Section~56.2, p.~334]{BushnellHenniart}. For every
$g\in\OO_D^\times$, the reduced norm $\nrd(g)$ belongs to
$\Z_p^\times$, on which $\chi$ is trivial. Hence $\OO_p^\times$
fixes the whole one-dimensional space of $\rho$, and again
$\dim\rho^{\OO_p^\times}=1$.

Now let $q$ be a finite prime at which $Q$ splits. Under the
identification $Q_q^\times\simeq\mathrm{GL}_2(\Q_q)$, local
transfer is the identity, so we can compute the fixed space
directly in $\pi_{f,q}$. In the local matrix model,
\[
  \OO_q^\times
  =\left\{
    \begin{pmatrix}a&b\\ c&d\end{pmatrix}\in\mathrm{GL}_2(\Z_q):
    c\in q^{v_q(N)}\Z_q
  \right\}.
\]
Since $f$ has primitive level $N$, its local component
$\pi_{f,q}$ has conductor exponent $v_q(N)$. This agrees with
Casselman's conductor convention
\cite[Remark, pp.~306--307]{Casselman}. Since the central
character is trivial, the newvector theorem
\cite[Theorem~1, p.~302]{Casselman} gives
\[
  \dim \pi_{f,q}^{\OO_q^\times}=1.
\]
For $q\nmid N$, we have $\OO_q^\times=\mathrm{GL}_2(\Z_q)$,
so this is the usual one-dimensional spherical fixed space.

It remains to consider the infinite place. Since $f$ has weight
two and trivial character, its discrete-series component at
infinity transfers to the trivial representation of
$\mathbb H^\times$
\cite[Theorem~4.1, p.~1126 and Remark~9.6, p.~1135]{BadulescuRenard2010}.
Together with the calculation at the finite ramified primes,
this shows that $f$ admits a local transfer at every place
where $Q$ is ramified. The global Jacquet--Langlands
correspondence therefore gives a transfer $\pi_f^Q$
\cite[Theorem~18.1(a), p.~1159]{BadulescuRenard2010}.
At each finite ramified prime $p$, the local component
$\pi_{f,p}^Q$ is the representation $\rho$ considered above.
At each split prime $q$, we have $\pi_{f,q}^Q\simeq\pi_{f,q}$.
Thus every factor in the product defining $m_f$ is one, and
\[
  m_f=\prod_{p<\infty}
      \dim_{\mathbb C}(\pi_{f,p}^Q)^{\OO_p^\times}=1.
\]

By the coefficient comparison in Section~\ref{subsec:brandt-trace},
the coefficient of $f(\tau)$ in $F_{N_1,N_2}$ is therefore
$\gamma_{f,1}=2m_f=2$. Since $f$ has primitive level $N$,
the only translate $f(d\tau)$ occurring at level $N$ has
$d=1$. Thus the full contribution of $f$ to $F_{N_1,N_2}$
is exactly $2f(\tau)$. This proves the assertion whenever
$v_p(N_1)$ is odd for every $p\mid N_1$.

\subsection{Moving prime powers with even exponent between the parameters}
\label{subsec:even-transfer}

It remains to treat the case where $p^{2s}\parallel N_1$ for
some prime $p$ and some $s\geq1$. We shall use the prime-power
recursions of Section~\ref{sec:recursion} to show that moving
$p^{2s}$ from $N_1$ to $N_2$ changes $F_{N_1,N_2}$ by an
oldform of level $N$. Thus the coefficient of every newform
of primitive level $N$ is preserved. Repeating this step for
each such prime reduces the problem to the case treated in
the preceding subsection.

In the following identity, each form of level $M\mid N$ is
viewed as a form of level $N$ via the inclusion
$S_2(\Gamma_0(M))\hookrightarrow S_2(\Gamma_0(N))$,
$g(\tau)\mapsto g(\tau)$.

\begin{lemma}\label{lem:even-power-transfer}
Let $(N_1,N_2)$ be a definite coprime pair and put $N=N_1N_2$.
Suppose that $p^{2s}\parallel N_1$ for some prime $p$ and some
integer $s\geq1$. Then
\begin{equation}\label{eq:even-power-transfer-F}
  F_{N_1/p^{2s},\,p^{2s}N_2}-F_{N_1,N_2}
  =
  2\sum_{j=0}^{s-1}
  \bigl(
    F_{N_1/p^{2s},\,p^{2j+1}N_2}
    -F_{N_1/p^{2s},\,p^{2j}N_2}
  \bigr).
\end{equation}
In particular, the difference on the left belongs to
$S_2^{\mathrm{old}}(N)$. Hence $F_{N_1,N_2}$ and
$F_{N_1/p^{2s},\,p^{2s}N_2}$ have the same projection onto
$S_2^{\new}(N)$.
\end{lemma}

\begin{proof}
Since $p^{2s}\parallel N_1$ and $(N_1,N_2)=1$, the prime $p$
divides neither $N_1/p^{2s}$ nor $N_2$. We may therefore apply
the recursions of Section~\ref{sec:recursion} with initial pair
$(N_1/p^{2s},N_2)$. Removing $p^{2s}$ from $N_1$ preserves
its squarefree part, so this pair is still definite.

We first compare the class numbers. At exponent one,
\eqref{eq:gamma} and \eqref{eq:local-plus} give
\[
  H^{(N_1/p^{2s},\,pN_2)}-H^{(N_1/p^{2s},\,N_2)}
  =(\Xop+p\Vop)H^{(N_1/p^{2s},\,N_2)}.
\]
Indeed, at a positive index $D$, the difference is
$\kr{-D}{p}H^{(N_1/p^{2s},\,N_2)}(D)$ if $-D/p^2$ is not an
integral discriminant, and $pH^{(N_1/p^{2s},\,N_2)}(D/p^2)$
otherwise. This uses the same discriminant convention at $p=2$.
At $D=0$, both sides equal $pH^{(N_1/p^{2s},\,N_2)}(0)$
by \eqref{eq:H-zero}.

For $j\geq1$, subtracting \eqref{eq:even-plus} from
\eqref{eq:odd-plus} and using the exponent-one identity gives
\[
  \begin{aligned}
  &H^{(N_1/p^{2s},\,p^{2j+1}N_2)}
    -H^{(N_1/p^{2s},\,p^{2j}N_2)}\\
  &\qquad =
    \bigl(p^{2j}\Vop^j\Xop
          +p^{2j+1}\Vop^{j+1}
          -p^{2j-1}\Vop^j\bigr)
    H^{(N_1/p^{2s},\,N_2)}.
  \end{aligned}
\]
Now sum over $0\leq j<s$, using the exponent-one identity for
$j=0$. The terms without $\Xop$ telescope, starting with
$p\Vop$ at $j=0$ and leaving only $p^{2s-1}\Vop^s$.
Hence
\[
  \begin{aligned}
  &\sum_{j=0}^{s-1}
    \bigl(H^{(N_1/p^{2s},\,p^{2j+1}N_2)}
          -H^{(N_1/p^{2s},\,p^{2j}N_2)}\bigr)\\
  &\qquad =
    \left(\sum_{j=0}^{s-1}p^{2j}\Vop^j\Xop
          +p^{2s-1}\Vop^s\right)
    H^{(N_1/p^{2s},\,N_2)}\\
  &\qquad =
    \frac12\bigl(H^{(N_1/p^{2s},\,p^{2s}N_2)}
                 -H^{(N_1,\,N_2)}\bigr),
  \end{aligned}
\]
where the last equality follows by subtracting
\eqref{eq:even-minus} from \eqref{eq:even-plus}.

For each $n\geq0$, evaluate this class-number identity at
$D=4n-r^2$ and sum over $r^2\leq4n$. This gives the same
identity for the weight-two series obtained by setting $z=0$.
We now take the cuspidal component at level $N$. By
\eqref{eq:res-B-basis}, each Eisenstein correction in these
series is a linear combination of the Eisenstein series
$E_2(\tau)-dE_2(d\tau)$ with $d\mid N$, so it lies in the
Eisenstein subspace at level $N$. The cuspidal components
are therefore precisely the forms $F$ in
\eqref{eq:even-power-transfer-F}, proving that identity.

Finally, each form on the right of
\eqref{eq:even-power-transfer-F} comes from a level
\[
  (N_1/p^{2s})\,p^kN_2=\frac{N}{p^{2s-k}},
  \qquad 0\leq k<2s.
\]
Each such level is a proper divisor of $N$, so the difference
on the left lies in $S_2^{\mathrm{old}}(N)$. The two forms
therefore have the same projection onto $S_2^{\new}(N)$.
\end{proof}

For example, \eqref{eq:even-power-transfer-F} with $p=2$ gives
$F_{5,4}-F_{20,1}=2(F_{5,2}-F_{5,1})=0$, since
$S_2(10)=S_2(5)=0$ by the genus formula
\cite[Proposition~6.1]{Stein}. At level $30$ the oldspace is
nonzero, and Section~\ref{sec:examples-same-level} exhibits
two pairs giving distinct cusp forms.

\begin{proof}[Proof of Theorem~\ref{thm:newform-coverage}]
Move each exact prime power $p^{2s}\parallel N_1$ of positive
even exponent from $N_1$ to $N_2$. Each move preserves
coprimality, the squarefree part $N_0$ of the first parameter,
and the product $N$. By Lemma~\ref{lem:even-power-transfer}
it also preserves the newspace projection. In the resulting
pair every prime in the first parameter has odd exponent.
Section~\ref{subsec:coverage-fixed} therefore gives the
component $2f$ for each $f\in\mathcal S_N^{\new}$. The remaining
terms are precisely the contributions from proper divisor
levels, proving the assertion.
\end{proof}
\section{Hecke separation and formulas for individual coefficients}
\label{sec:newform-coefficients}

Fix a definite pair and write $F=F_{N_1,N_2}$. Theorem~\ref{thm:newform-coverage}
identifies the component attached to a normalized newform of primitive
level $N$ as $2f$. We construct a projection onto this component using
Hecke operators with indices prime to $N$.

\subsection{The cyclic Hecke space and finite computation}
\label{sec:finite-cyclic-space}

By the newform decomposition, $S_2(N)$ is the direct sum, over
normalized newforms $f$ of primitive levels $M\mid N$, of the
spaces spanned by $f(d\tau)$ with $d\mid N/M$
\cite[Theorem~9.4 and Definition~9.9]{Stein}.

At any level $M\geq1$, we use the following normalization of
the Hecke operators. For $g=\sum_{r\geq1}a_rq^r\in S_2(M)$,
\begin{equation}\label{eq:elliptic-Hecke}
  [q^r]T_ng
  =\sum_{\substack{d\mid(n,r)\\(d,M)=1}}d\,a_{nr/d^2}.
\end{equation}
In particular, for a prime $p\mid M$ this gives
\[
  T_pg=U_pg=\sum_{r\geq1}a_{pr}q^r.
\]

For the finite computations below, we use the weight-two
Sturm bound
\begin{equation}\label{eq:Sturm-bound}
  B_M=\left\lceil\frac{M}{6}
      \prod_{p\mid M}(1+p^{-1})\right\rceil.
\end{equation}
By the valence formula applied to the full-level norm
\cite[Theorem~2.11, p.~17]{Stein}, two forms in $S_2(M)$
are equal if their first $B_M$ Fourier coefficients are equal.

We call $T_n$ a good Hecke operator at level $N$ when $(n,N)=1$.
Such operators commute and preserve the rational structure of
$S_2(N)$. For the trivial character, $T_\ell$ at a good prime
is self-adjoint for the Petersson inner product
\cite[Section~2.4, p.~19]{Cremona}. The good Hecke multiplication
relations express each good $T_n$ as a real polynomial in the
commuting prime operators, so each satisfies
$\langle T_ng,h\rangle=\langle g,T_nh\rangle$.
They are consequently simultaneously diagonalizable over $\C$.
The following bound makes their action accessible from finitely
many class-number coefficients.

\begin{lemma}\label{lem:good-Hecke-bound}
Put $L=N\prod_{p\mid N}p$, and use the Sturm bound $B_L$ of
\eqref{eq:Sturm-bound}. On $S_2(N)$ the operators
\[
 T_n,\qquad 1\leq n\leq B_L,\quad(n,N)=1,
\]
linearly span over $\Q$ the algebra generated by all good
Hecke operators.
\end{lemma}
\begin{proof}
For $p\mid N$ write $(V_ph)(\tau)=h(p\tau)$. On $q$-expansions
$V_pU_p$ retains precisely the terms of index divisible by $p$.
Thus for $g\in S_2(N)$ we have
\[
 \prod_{p\mid N}(1-V_pU_p)g
 =\sum_{\substack{n\geq1\\(n,N)=1}}[q^n]g\,q^n
 \in S_2(L).
\]
At each step $U_p$ preserves the current level, which is divisible
by $p$, and $V_p$ raises it by at most a factor $p$.

For every $n$ prime to $N$ consider the column
$(a_n(f))_f$, indexed by all normalized newforms of primitive
levels dividing $N$. Suppose a linear functional with coefficients
$c_f$ annihilates these columns for $n\leq B_L$.
Apply the preceding product to $g=\sum_f c_f f$. Its first $B_L$
coefficients vanish, so the Sturm bound at level $L$ gives
$\sum_f c_f a_n(f)=0$ for every $n$ prime to $N$. Thus every
column belongs to the complex span of those with $n\leq B_L$.

The action of a good $T_n$ on each $f(d\tau)$ at level $N$ is
multiplication by $a_n(f)$. The same span relation therefore
holds for the operators on $S_2(N)$. Their matrices in a rational
basis are rational, so the span relation descends to $\Q$ by
row reduction. Finally the Hecke relation
\[
 T_uT_v=\sum_{d\mid(u,v)}d\,T_{uv/d^2}\qquad ((uv,N)=1)
\]
shows that their span is an algebra.
\end{proof}

By Lemma~\ref{lem:good-Hecke-bound},
\begin{equation}\label{eq:good-Hecke-cyclic-space}
 W=\Span_{\Q}\{T_nF:(n,N)=1\}
  =\Span_{\Q}\{T_nF:1\leq n\leq B_L,\ (n,N)=1\}.
\end{equation}
This space is stable under all good Hecke operators. It vanishes
exactly when $F=0$, in which case we set $P(X)=1$. For the rest
of this section suppose $F\ne0$. Grouping the translates of each
newform, write
\begin{equation}\label{eq:active-newform-decomposition}
 F=\sum_{j=1}^{r}F_j,
 \qquad
 F_j=\sum_{d\mid N/M_j}c_{j,d}f_j(d\tau)\ne0 ,
\end{equation}
where the $f_j$ are distinct normalized newforms of primitive
levels $M_j\mid N$, with conjugates listed separately. By strong
multiplicity one they have distinct eigensystems away from $N$.
Since $T_nF_j=a_n(f_j)F_j$ for $(n,N)=1$, we have
\[
 W_{\C}:=W\otimes_{\Q}\C\ \subseteq\ \bigoplus_{j=1}^r\C F_j.
\]
In particular, the translates in a given $F_j$ contribute at most
one dimension to $W_{\C}$. We next show that each $F_j$ belongs
to this space.

\subsection{A separating operator and its polynomial}
\label{sec:Hecke-polynomial}

\begin{proposition}\label{prop:separating-polynomial}
There is an integral linear combination $T$ of the good Hecke
operators in Lemma~\ref{lem:good-Hecke-bound} whose eigenvalues
$\alpha_1,\ldots,\alpha_r$ on the components $F_1,\ldots,F_r$
in \eqref{eq:active-newform-decomposition} are real and pairwise
distinct. For such a choice of $T$, we have
\[
  W_{\C}=\bigoplus_{j=1}^r \C F_j.
\]
In particular, $\dim_{\Q}W=r$, and the characteristic polynomial
of $T$ on $W$ is
\begin{equation}\label{eq:separating-Hecke-polynomial}
  P(X)=\det(XI_W-T|_W)
      =\prod_{j=1}^r(X-\alpha_j)\in\Q[X].
\end{equation}
\end{proposition}
\begin{proof}
List the operators of Lemma~\ref{lem:good-Hecke-bound} as
$T_{n_1},\ldots,T_{n_s}$ and set
\[
 T(t)=\sum_{\nu=1}^s t^{\nu-1}T_{n_\nu}.
\]
For $j\ne k$ the difference between the eigenvalues of $T(t)$ on
$F_j$ and $F_k$ is
\[
 \sum_{\nu=1}^s
   \bigl(a_{n_\nu}(f_j)-a_{n_\nu}(f_k)\bigr)t^{\nu-1}.
\]
This polynomial is nonzero, since agreement on the spanning
list would imply agreement on the entire good Hecke algebra.
Avoiding the roots of these finitely many polynomials gives an
integer $t$ for which $T(t)$ separates the $F_j$.

For any such separating $T$, the eigenvalues $\alpha_j$ are
real by self-adjointness. Interpolation gives
\[
 \left(\prod_{k\ne j}
    \frac{T-\alpha_k I}{\alpha_j-\alpha_k}\right)F=F_j .
\]
The left side belongs to $W_{\C}$, proving the reverse inclusion.
In the basis $F_1,\ldots,F_r$, the operator $T$ is diagonal,
which gives \eqref{eq:separating-Hecke-polynomial}. Its
characteristic polynomial is rational since $T$ preserves $W$.
\end{proof}

We call a Galois orbit of the newforms in
\eqref{eq:active-newform-decomposition} a \emph{constituent}
of $F$. A constituent is \emph{rational} if its coefficient
field is $\Q$, and \emph{nonrational} otherwise.

\begin{proposition}\label{prop:factor-coefficient-fields}
For a separating $T$, the irreducible factors of $P$ over $\Q$
are in bijection with the constituents of $F$. Each factor occurs
once, and its degree equals the degree of the corresponding
newform coefficient field. If $\alpha$ is a root belonging to a
newform $f$, then
\[
 \Q(\alpha)=\Q\bigl(a_n(f):n\geq1\bigr).
\]
In particular, these coefficient fields are totally real.
\end{proposition}
\begin{proof}
The coefficients of $F$ are rational. By uniqueness of the
newform decomposition, if $f$ occurs, so does every conjugate
$f^\iota$ for $\iota:K_f\hookrightarrow\C$. Indeed the
coefficients $c_{j,d}$ in \eqref{eq:active-newform-decomposition}
are algebraic, as one sees by solving for them through the Sturm
bound in the basis of newforms and their translates. If
$T=\sum_\nu c_\nu T_{n_\nu}$ with $c_\nu\in\Z$, then
$\alpha=\sum_\nu c_\nu a_{n_\nu}(f)$ belongs to $K_f$ and the
eigenvalue on $f^\iota$ is $\iota(\alpha)$. Distinct embeddings
give distinct newforms and hence distinct values of
$\iota(\alpha)$ by separation. Thus $[\Q(\alpha):\Q]=[K_f:\Q]$
and $\Q(\alpha)=K_f$. The conjugates of $\alpha$ exhaust one
irreducible factor of $P$. The result follows since all roots
of $P$ are simple and real.
\end{proof}

First evaluate $b(1)$ by \eqref{eq:res-F1-class}. If $b(1)=0$
then $P=1$ by Theorem~\ref{thm:res-zero}. Otherwise compute the
first $B_N$ coefficients of the forms $T_nF$ in the finite list
\eqref{eq:good-Hecke-cyclic-space}. By the Sturm bound, any
maximal independent set of these vectors gives a basis of $W$.
To obtain the matrices of the spanning operators in this basis
we also need the first $B_N$ coefficients of $T_mT_nF$ for
$m,n\leq B_L$ with $(mn,N)=1$. Applying
\eqref{eq:elliptic-Hecke} twice shows that the values $b(k)$
with $k\leq B_NB_L^2$ suffice.

One can first test a single good $T_p$ for a squarefree
characteristic polynomial. For example, if $a_p(f)$ is rational
but $K_f\ne\Q$, this test fails because all conjugates have the
same eigenvalue. In general, testing $T(t)$ for $t=1,2,\ldots$
terminates by Proposition~\ref{prop:separating-polynomial}.
This computes $T$ and $P$ without first finding a newform basis.
The choice of a root corresponding to a specified form is a
separate step. If good eigenvalues of that form are known, one
can match them with those of the projected series below.

\subsection{Projection and proof of Theorem~\ref{thm:main-coefficients}}
\label{sec:Hecke-projections}

For a root $\alpha$ of $P$ put
\begin{equation}\label{eq:general-Hecke-projection}
 Q_\alpha(X)=\frac{P(X)}{X-\alpha},\qquad
 G_\alpha=\frac{Q_\alpha(T)F}{Q_\alpha(\alpha)}.
\end{equation}
Since $P$ has simple roots, $Q_\alpha(\alpha)\ne0$. The
interpolation in Proposition~\ref{prop:separating-polynomial}
shows that $G_\alpha$ is the unique $F_j$ with eigenvalue
$\alpha$. Write $f_\alpha$ for the corresponding normalized
newform and $M\mid N$ for its primitive level.

\begin{proposition}
\label{prop:newform-coefficients}
The form $G_\alpha$ is nonzero, has coefficients in $\Q(\alpha)$,
and has the form
\begin{equation}\label{eq:general-projected-oldforms}
 G_\alpha(\tau)=\sum_{d\mid N/M}c_d f_\alpha(d\tau),
 \qquad c_d\in\Q(\alpha).
\end{equation}
If $m$ is its first nonzero Fourier index, then
\begin{equation}\label{eq:newform-coefficients}
 a_n(f_\alpha)=\frac{[q^{mn}]G_\alpha}{[q^m]G_\alpha}
 \qquad(n\ge1,\ (n,N)=1).
\end{equation}
\end{proposition}
\begin{proof}
The decomposition follows from \eqref{eq:active-newform-decomposition}.
By \eqref{eq:general-Hecke-projection}, $G_\alpha$ has coefficients
in $\Q(\alpha)$, the coefficient field of $f_\alpha$ by
Proposition~\ref{prop:factor-coefficient-fields}. Comparing the
coefficients at the divisors $d$ of $N/M$ in increasing order gives
\[
 c_d=[q^d]G_\alpha-\sum_{\substack{e\mid d\\e<d}}
                  c_e\,a_{d/e}(f_\alpha)\in\Q(\alpha),
\]
since $a_1(f_\alpha)=1$. The first nonzero index $m$ is the least
$d$ with $c_d\ne0$, and $[q^m]G_\alpha=c_m$. If $(n,N)=1$,
then $d\mid N/M$ divides $mn$ exactly when it divides $m$.
Hence
\[
 [q^{mn}]G_\alpha
 =\sum_{d\mid m}c_d\,a_{mn/d}(f_\alpha)
 =c_m a_n(f_\alpha),
\]
proving \eqref{eq:newform-coefficients}.
\end{proof}

Conjugation carries $G_\alpha$ to $G_{\iota(\alpha)}$ under
any embedding $\iota:\Q(\alpha)\hookrightarrow\C$, since $T$,
$P$ and $F$ are rational. In particular the projected forms
for the roots of a single irreducible factor have rational sum,
and $F=\sum_{P(\alpha)=0}G_\alpha$.

\begin{proof}[Proof of Theorem~\ref{thm:main-coefficients}]
Let $f$ have primitive level $N$. By
Theorem~\ref{thm:newform-coverage}, its component in $F$ is
$2f$. Propositions~\ref{prop:separating-polynomial}
and~\ref{prop:factor-coefficient-fields} show that $\alpha_f$
is a simple root of $P$ and generates $K_f$. In
\eqref{eq:general-projected-oldforms} only $d=1$ is possible,
so the projection identity becomes
\begin{equation}\label{eq:coverage-coefficients}
 Q_{\alpha_f}(T)F=2Q_{\alpha_f}(\alpha_f)f .
\end{equation}
Taking $[q^n]$ proves the first equality of
\eqref{eq:intro-coefficients} for every $n\geq1$.

For the second equality, expand $Q_{\alpha_f}(T)$ using the
fixed expression for $T$, the identity $T_1=I$ and
\[
 T_uT_v=\sum_{d\mid(u,v)}d\,T_{uv/d^2}\qquad((uv,N)=1).
\]
Collecting equal indices gives
$Q_{\alpha_f}(T)=\sum_{(m,N)=1}c_{\alpha_f,m}T_m$
with finitely many nonzero coefficients in $K_f$ independent
of $n$. Applying \eqref{eq:elliptic-Hecke} to each summand
yields the asserted formula in terms of $b(k)$.
\end{proof}

Suppose that $P$ is linear. The unique constituent of $F$ is
rational and corresponds to an isogeny class of elliptic curves
over $\Q$ \cite[Theorem~7.14]{Shimura}. For a curve $\mathcal E$
in this class write $f_{\mathcal E}$ for the associated newform.
Since $G_\alpha=F$ and $b(1)\ne0$,
\eqref{eq:newform-coefficients} gives
$a_n(f_{\mathcal E})=b(n)/b(1)$ for $(n,N)=1$. Thus at any
prime $\ell\nmid N$ we have
\begin{equation}\label{eq:general-point-count}
 \#\mathcal E(\F_\ell)
 =\ell+1-\frac{b(\ell)}{b(1)}
 =\ell+1-\frac{\displaystyle\sum_{r^2\leq4\ell}
          \HN(4\ell-r^2)-2(\ell+1)}{b(1)} .
\end{equation}
The ratio $b(n)/b(1)$ gives every coefficient of $f_{\mathcal E}$
precisely when $F=b(1)f_{\mathcal E}$. This holds, in particular, if the
conductor is $N$, by Theorem~\ref{thm:newform-coverage}.
For a lower conductor, \eqref{eq:general-projected-oldforms}
may contain nontrivial translates.

\section{Examples of Hecke separation}
\label{sec:examples}

At level $30$ we separate two different primitive levels. At
level $35$ all the newforms have the same primitive level, and
we separate the two embeddings of a quadratic coefficient field.
We use Cremona labels for rational newforms \cite{CremonaData}.
The dimensions below follow from the genus formula
\cite[Proposition~6.1]{Stein} and the newform decomposition.

\subsection{Removing an oldform at level 30}
\label{sec:examples-same-level}\label{ex:same-level30}
There is a unique normalized newform at each of the primitive
levels $15$ and $30$. The oldspace at level $30$ has basis
$f_{15\mathrm a}(\tau),f_{15\mathrm a}(2\tau)$. By
Theorem~\ref{thm:newform-coverage}, $F_{3,5}=2f_{15\mathrm a}$,
while $F_{30,1}$ and $F_{3,10}$ both have newspace projection
$2f_{30\mathrm a}$. Applying \eqref{eq:intro-F}
at four indices gives
\[
\begin{array}{c|rrrr}
 & [q] & [q^2] & [q^7] & [q^{14}]\\ \hline
 F_{3,5}  &2&-2& 0&0\\
 F_{30,1} &2&-2&-8&8\\
 F_{3,10} &6&-6&-8&8
\end{array}.
\]
The first row gives $a_7(f_{15\mathrm a})=0$. Thus $T_7$
annihilates the oldspace, including the translate by $2$.
The entry $[q^7]F_{3,10}=-8$ gives $a_7(f_{30\mathrm a})=-4$,
so $T_7F_{3,10}=-8f_{30\mathrm a}$. Writing $b(n)=[q^n]F_{3,10}$,
we obtain, for all $n\geq1$,
\begin{equation}\label{eq:30-newform-coefficients}
 a_n(f_{30\mathrm a})
 =-\frac{b(7n)+7b(n/7)}8 .
\end{equation}
Here $b(n/7)=0$ if $7\nmid n$. In particular $a_2(f_{30\mathrm a})=-1$. The first two
coefficients of the oldspace basis are $(1,-1)$ and $(0,1)$.
Subtracting $2f_{30\mathrm a}$ and comparing these coefficients
therefore gives
\begin{equation}\label{eq:same-level30}
 F_{30,1}=2f_{30\mathrm a},\qquad
 F_{3,10}=2f_{30\mathrm a}+4f_{15\mathrm a}.
\end{equation}
For $T=T_7$ the two polynomials $P$ are $X+4$ and $X(X+4)$.
The additional root $0$ records the lower-level form.

\subsection{Separating conjugate newforms at level 35}
\label{sec:Separating}\label{ex:level35}
Put $F=F_{5,7}$ and $b(n)=[q^n]F$. Here $S_2(35)$ has
dimension three, and all proper divisor levels have zero cusp
space. Thus each newform in $F$ occurs with coefficient $2$.
The values of $\lambda$ at $1,5,7,35$ are $1,-5,7,-35$,
respectively. From \eqref{eq:intro-F} and
\eqref{eq:elliptic-Hecke} we get
\begin{equation}\label{eq:35-cyclic-matrix}
\begin{array}{c|rrrr}
 n &[q^n]F &[q^n]T_2F &[q^n]T_2^2F &[q^n]T_2^3F\\ \hline
 1 & 6 & -2  &  18 & -26\\
 2 &-2 & 18  & -26 &  98\\
 3 & 0 &-16  &   8 & -72
\end{array}.
\end{equation}
The first three columns have determinant $-1088$. Thus
$F,T_2F,T_2^2F$ form a basis and the first three coefficients
determine a form in $S_2(35)$. The last column gives
$T_2^3F=4T_2F-T_2^2F$, so the characteristic polynomial is
\begin{equation}\label{eq:35-Hecke-polynomial}
 P(X)=X(X^2+X-4).
\end{equation}
The root zero corresponds to the rational newform $f_{35\mathrm a}$.
The other two roots $\alpha=(-1\pm\sqrt{17})/2$ correspond to
conjugate newforms $f_\alpha$ with $a_2(f_\alpha)=\alpha$.

At $0$ the interpolation polynomial is $1-(X^2+X)/4$.
At either quadratic root it is
$X(X+1+\alpha)/(\alpha(2\alpha+1))$. Applying these polynomials
to $F$ and using $T_2^2=T_4+2I$ yields
\begin{align}
 8f_{35\mathrm a}&=(2I-T_2-T_4)F,
 \label{eq:35-rational-projection}\\
 f_\alpha&=\frac{(T_2^2+(1+\alpha)T_2)F}{2\alpha(2\alpha+1)} .
 \label{eq:35-quadratic-coefficients}
\end{align}
For instance, the row $n=3$ in \eqref{eq:35-cyclic-matrix} gives
\[
 a_3(f_{35\mathrm a})=1,\qquad
 a_3(f_\alpha)=\frac{8-16(1+\alpha)}{2\alpha(2\alpha+1)}
              =-(1+\alpha).
\]
Thus the two conjugates have distinct third coefficients although
their contributions to $b(3)$ combine with the rational one to
give zero.

For odd $n$, only $d=1$ contributes to \eqref{eq:elliptic-Hecke}
for $T_2$ and $T_4$. Thus the two projection formulas simplify to
\begin{equation}\label{eq:35-odd-indices}
\begin{aligned}
 8a_n(f_{35\mathrm a})&=2b(n)-b(2n)-b(4n),\\
 2\alpha(2\alpha+1)a_n(f_\alpha)
   &=b(4n)+2b(n)+(1+\alpha)b(2n).
\end{aligned}
\end{equation}

Take $n=5$, a prime divisor of the level. At indices $5,10,20$
the class-number sums in \eqref{eq:intro-F} reduce, respectively,
to
\[
 H^{(5,7)}(20)=4,\qquad H^{(5,7)}(40)=4,\qquad
 H^{(5,7)}(80)+2H^{(5,7)}(55)=12+2\cdot8=28 .
\]
Only $r=0,\pm5$ contribute to the last sum. Subtracting the
Eisenstein terms $2,6,14$ gives $b(5)=2$, $b(10)=-2$ and
$b(20)=14$. Hence \eqref{eq:35-odd-indices} gives
\[
 a_5(f_{35\mathrm a})=\frac{2\cdot2-(-2)-14}{8}=-1,\qquad
 a_5(f_\alpha)=\frac{14+4-2(1+\alpha)}{2\alpha(2\alpha+1)}=1
\]
for either quadratic root. Thus the single good operator $T_2$
separates the three forms and recovers their individual
coefficients at the prime $5$ dividing the level.

\appendix
\section{Separating Hecke polynomials for levels at most 100}
\label{app:polynomials}
\renewcommand{\thetable}{\thesection.\arabic{table}}

Table~\ref{tab:separating-polynomials} lists the Galois orbits
of newforms occurring in $F$, including those of lower level.
We use Cremona labels \cite{CremonaData} for rational orbits.
For other orbits, $M[i]$ denotes entry $i$ of
\texttt{mfeigenbasis(mfinit([M,2],0))} in PARI/GP~2.17.2
\cite{PARI}, counting rational orbits as well.

\begingroup
\footnotesize
\setlength{\LTcapwidth}{0.95\linewidth}
\setlength{\tabcolsep}{3pt}
\renewcommand{\arraystretch}{1.02}
\begin{longtable}{@{}r c >{\raggedright\arraybackslash}p{0.27\textwidth} c >{\raggedright\arraybackslash}p{0.48\textwidth}@{}}
\caption{Hecke data for the $152$ definite pairs with $N\leq100$ and $F_{N_1,N_2}\ne0$.}
\label{tab:separating-polynomials}\\
\toprule
$N$ & $(N_1,N_2)$ & Newform orbits & $T$ & $P(X)$\\
\midrule
\endfirsthead
\multicolumn{5}{c}{\tablename~\thetable\ (continued)}\\
\toprule
$N$ & $(N_1,N_2)$ & Newform orbits & $T$ & $P(X)$\\
\midrule
\endhead
\midrule
\multicolumn{5}{r}{Continued on the next page}\\
\endfoot
\bottomrule
\endlastfoot
$11$ & $(11,1)$ & $11\mathrm{a}$ & $T_{19}$ & \(X\)\\
\addlinespace[1.5pt]
$14$ & $(2,7)$ & $14\mathrm{a}$ & $T_{5}$ & \(X\)\\*
$14$ & $(7,2)$ & $14\mathrm{a}$ & $T_{5}$ & \(X\)\\
\addlinespace[1.5pt]
$15$ & $(3,5)$ & $15\mathrm{a}$ & $T_{7}$ & \(X\)\\*
$15$ & $(5,3)$ & $15\mathrm{a}$ & $T_{7}$ & \(X\)\\
\addlinespace[1.5pt]
$17$ & $(17,1)$ & $17\mathrm{a}$ & $T_{3}$ & \(X\)\\
\addlinespace[1.5pt]
$19$ & $(19,1)$ & $19\mathrm{a}$ & $T_{2}$ & \(X\)\\
\addlinespace[1.5pt]
$20$ & $(5,4)$ & $20\mathrm{a}$ & $T_{11}$ & \(X\)\\*
$20$ & $(20,1)$ & $20\mathrm{a}$ & $T_{11}$ & \(X\)\\
\addlinespace[1.5pt]
$21$ & $(3,7)$ & $21\mathrm{a}$ & $T_{23}$ & \(X\)\\*
$21$ & $(7,3)$ & $21\mathrm{a}$ & $T_{23}$ & \(X\)\\
\addlinespace[1.5pt]
$22$ & $(11,2)$ & $11\mathrm{a}$ & $T_{19}$ & \(X\)\\
\addlinespace[1.5pt]
$23$ & $(23,1)$ & $23[1]$ & $T_{3}$ & \(X^{2} - 5\)\\
\addlinespace[1.5pt]
$24$ & $(3,8)$ & $24\mathrm{a}$ & $T_{7}$ & \(X\)\\*
$24$ & $(8,3)$ & $24\mathrm{a}$ & $T_{7}$ & \(X\)\\
\addlinespace[1.5pt]
$26$ & $(2,13)$ & $26\mathrm{b}$, $26\mathrm{a}$ & $T_{23}$ & \(X\bigl(X + 4\bigr)\)\\*
$26$ & $(13,2)$ & $26\mathrm{b}$, $26\mathrm{a}$ & $T_{23}$ & \(X\bigl(X + 4\bigr)\)\\
\addlinespace[1.5pt]
$27$ & $(27,1)$ & $27\mathrm{a}$ & $T_{2}$ & \(X\)\\
\addlinespace[1.5pt]
$28$ & $(7,4)$ & $14\mathrm{a}$ & $T_{5}$ & \(X\)\\
\addlinespace[1.5pt]
$29$ & $(29,1)$ & $29[1]$ & $T_{7}$ & \(X^{2} - 8\)\\
\addlinespace[1.5pt]
$30$ & $(2,15)$ & $30\mathrm{a}$ & $T_{11}$ & \(X\)\\*
$30$ & $(3,10)$ & $15\mathrm{a}$, $30\mathrm{a}$ & $T_{7}$ & \(X\bigl(X + 4\bigr)\)\\*
$30$ & $(5,6)$ & $15\mathrm{a}$, $30\mathrm{a}$ & $T_{7}$ & \(X\bigl(X + 4\bigr)\)\\*
$30$ & $(30,1)$ & $30\mathrm{a}$ & $T_{11}$ & \(X\)\\
\addlinespace[1.5pt]
$31$ & $(31,1)$ & $31[1]$ & $T_{19}$ & \(X^{2} - 5\)\\
\addlinespace[1.5pt]
$32$ & $(32,1)$ & $32\mathrm{a}$ & $T_{3}$ & \(X\)\\
\addlinespace[1.5pt]
$33$ & $(3,11)$ & $33\mathrm{a}$ & $T_{19}$ & \(X\)\\*
$33$ & $(11,3)$ & $11\mathrm{a}$, $33\mathrm{a}$ & $T_{29}$ & \(X\bigl(X + 6\bigr)\)\\
\addlinespace[1.5pt]
$34$ & $(2,17)$ & $34\mathrm{a}$ & $T_{5}$ & \(X\)\\*
$34$ & $(17,2)$ & $17\mathrm{a}$, $34\mathrm{a}$ & $T_{3}$ & \(X\bigl(X + 2\bigr)\)\\
\addlinespace[1.5pt]
$35$ & $(5,7)$ & $35\mathrm{a}$, $35[2]$ & $T_{2}$ & \(X\bigl(X^{2} + X - 4\bigr)\)\\*
$35$ & $(7,5)$ & $35\mathrm{a}$, $35[2]$ & $T_{2}$ & \(X\bigl(X^{2} + X - 4\bigr)\)\\
\addlinespace[1.5pt]
$37$ & $(37,1)$ & $37\mathrm{b}$, $37\mathrm{a}$ & $T_{2}$ & \(X\bigl(X + 2\bigr)\)\\
\addlinespace[1.5pt]
$38$ & $(2,19)$ & $38\mathrm{b}$, $38\mathrm{a}$ & $T_{5}$ & \(X\bigl(X + 4\bigr)\)\\*
$38$ & $(19,2)$ & $19\mathrm{a}$, $38\mathrm{b}$, $38\mathrm{a}$ & $T_{5}$ & \(X\bigl(X + 4\bigr)\bigl(X - 3\bigr)\)\\
\addlinespace[1.5pt]
$39$ & $(3,13)$ & $39\mathrm{a}$, $39[2]$ & $T_{19}$ & \(X\bigl(X^{2} - 8\bigr)\)\\*
$39$ & $(13,3)$ & $39\mathrm{a}$, $39[2]$ & $T_{19}$ & \(X\bigl(X^{2} - 8\bigr)\)\\
\addlinespace[1.5pt]
$40$ & $(5,8)$ & $20\mathrm{a}$, $40\mathrm{a}$ & $T_{3}$ & \(X\bigl(X + 2\bigr)\)\\*
$40$ & $(8,5)$ & $40\mathrm{a}$ & $T_{3}$ & \(X\)\\
\addlinespace[1.5pt]
$41$ & $(41,1)$ & $41[1]$ & $T_{3}$ & \(X^{3} - 4 X + 2\)\\
\addlinespace[1.5pt]
$42$ & $(2,21)$ & $14\mathrm{a}$, $42\mathrm{a}$ & $T_{5}$ & \(X\bigl(X + 2\bigr)\)\\*
$42$ & $(3,14)$ & $21\mathrm{a}$, $42\mathrm{a}$ & $T_{23}$ & \(X\bigl(X - 8\bigr)\)\\*
$42$ & $(7,6)$ & $14\mathrm{a}$, $21\mathrm{a}$, $42\mathrm{a}$ & $T_{11}$ & \(X\bigl(X + 4\bigr)\bigl(X - 4\bigr)\)\\*
$42$ & $(42,1)$ & $42\mathrm{a}$ & $T_{31}$ & \(X\)\\
\addlinespace[1.5pt]
$43$ & $(43,1)$ & $43\mathrm{a}$, $43[2]$ & $T_{2}$ & \(\bigl(X + 2\bigr)\bigl(X^{2} - 2\bigr)\)\\
\addlinespace[1.5pt]
$44$ & $(11,4)$ & $11\mathrm{a}$, $44\mathrm{a}$ & $T_{19}$ & \(X\bigl(X - 8\bigr)\)\\*
$44$ & $(44,1)$ & $11\mathrm{a}$, $44\mathrm{a}$ & $T_{19}$ & \(X\bigl(X - 8\bigr)\)\\
\addlinespace[1.5pt]
$45$ & $(5,9)$ & $15\mathrm{a}$, $45\mathrm{a}$ & $T_{2}$ & \(\bigl(X + 1\bigr)\bigl(X - 1\bigr)\)\\*
$45$ & $(45,1)$ & $45\mathrm{a}$ & $T_{7}$ & \(X\)\\
\addlinespace[1.5pt]
$46$ & $(2,23)$ & $46\mathrm{a}$ & $T_{3}$ & \(X\)\\*
$46$ & $(23,2)$ & $23[1]$, $46\mathrm{a}$ & $T_{3}$ & \(X\bigl(X^{2} - 5\bigr)\)\\
\addlinespace[1.5pt]
$47$ & $(47,1)$ & $47[1]$ & $T_{3}$ & \(X^{4} - 7 X^{2} + 4 X + 1\)\\
\addlinespace[1.5pt]
$48$ & $(3,16)$ & $24\mathrm{a}$, $48\mathrm{a}$ & $T_{11}$ & \(\bigl(X + 4\bigr)\bigl(X - 4\bigr)\)\\*
$48$ & $(48,1)$ & $48\mathrm{a}$ & $T_{7}$ & \(X\)\\
\addlinespace[1.5pt]
$50$ & $(2,25)$ & $50\mathrm{b}$, $50\mathrm{a}$ & $T_{3}$ & \(\bigl(X + 1\bigr)\bigl(X - 1\bigr)\)\\*
$50$ & $(50,1)$ & $50\mathrm{b}$, $50\mathrm{a}$ & $T_{3}$ & \(\bigl(X + 1\bigr)\bigl(X - 1\bigr)\)\\
\addlinespace[1.5pt]
$51$ & $(3,17)$ & $51\mathrm{a}$, $51[2]$ & $T_{2}$ & \(X\bigl(X^{2} + X - 4\bigr)\)\\*
$51$ & $(17,3)$ & $17\mathrm{a}$, $51\mathrm{a}$, $51[2]$ & $T_{2}$ & \(X\bigl(X + 1\bigr)\bigl(X^{2} + X - 4\bigr)\)\\
\addlinespace[1.5pt]
$52$ & $(13,4)$ & $26\mathrm{b}$, $26\mathrm{a}$, $52\mathrm{a}$ & $T_{3}$ & \(X\bigl(X + 3\bigr)\bigl(X - 1\bigr)\)\\*
$52$ & $(52,1)$ & $52\mathrm{a}$ & $T_{3}$ & \(X\)\\
\addlinespace[1.5pt]
$53$ & $(53,1)$ & $53\mathrm{a}$, $53[2]$ & $T_{7}$ & \(\bigl(X + 4\bigr)\bigl(X^{3} - 4 X^{2} + 4\bigr)\)\\
\addlinespace[1.5pt]
$54$ & $(2,27)$ & $54\mathrm{b}$, $54\mathrm{a}$ & $T_{5}$ & \(\bigl(X + 3\bigr)\bigl(X - 3\bigr)\)\\*
$54$ & $(27,2)$ & $27\mathrm{a}$, $54\mathrm{b}$, $54\mathrm{a}$ & $T_{5}$ & \(X\bigl(X + 3\bigr)\bigl(X - 3\bigr)\)\\
\addlinespace[1.5pt]
$55$ & $(5,11)$ & $55\mathrm{a}$, $55[2]$ & $T_{3}$ & \(X\bigl(X^{2} - 8\bigr)\)\\*
$55$ & $(11,5)$ & $11\mathrm{a}$, $55\mathrm{a}$, $55[2]$ & $T_{3}$ & \(X\bigl(X + 1\bigr)\bigl(X^{2} - 8\bigr)\)\\
\addlinespace[1.5pt]
$56$ & $(7,8)$ & $14\mathrm{a}$, $56\mathrm{b}$, $56\mathrm{a}$ & $T_{3}$ & \(X\bigl(X + 2\bigr)\bigl(X - 2\bigr)\)\\*
$56$ & $(8,7)$ & $14\mathrm{a}$, $56\mathrm{b}$, $56\mathrm{a}$ & $T_{3}$ & \(X\bigl(X + 2\bigr)\bigl(X - 2\bigr)\)\\
\addlinespace[1.5pt]
$57$ & $(3,19)$ & $57\mathrm{b}$, $57\mathrm{c}$, $57\mathrm{a}$ & $T_{7}$ & \(X\bigl(X + 5\bigr)\bigl(X - 3\bigr)\)\\*
$57$ & $(19,3)$ & $19\mathrm{a}$, $57\mathrm{b}$, $57\mathrm{c}$, $57\mathrm{a}$ & $T_{7}$ & \(X\bigl(X + 1\bigr)\bigl(X + 5\bigr)\bigl(X - 3\bigr)\)\\
\addlinespace[1.5pt]
$58$ & $(2,29)$ & $58\mathrm{b}$, $58\mathrm{a}$ & $T_{19}$ & \(X\bigl(X + 8\bigr)\)\\*
$58$ & $(29,2)$ & $29[1]$, $58\mathrm{b}$, $58\mathrm{a}$ & $T_{23}$ & \(X\bigl(X - 4\bigr)\bigl(X^{2} + 4 X - 28\bigr)\)\\
\addlinespace[1.5pt]
$59$ & $(59,1)$ & $59[1]$ & $T_{2}$ & \(X^{5} - 9 X^{3} + 2 X^{2} + 16 X - 8\)\\
\addlinespace[1.5pt]
$60$ & $(3,20)$ & $15\mathrm{a}$, $30\mathrm{a}$ & $T_{7}$ & \(X\bigl(X + 4\bigr)\)\\*
$60$ & $(5,12)$ & $15\mathrm{a}$, $20\mathrm{a}$, $30\mathrm{a}$ & $T_{7}$ & \(X\bigl(X + 4\bigr)\bigl(X - 2\bigr)\)\\*
$60$ & $(12,5)$ & $15\mathrm{a}$ & $T_{7}$ & \(X\)\\*
$60$ & $(20,3)$ & $15\mathrm{a}$, $20\mathrm{a}$ & $T_{7}$ & \(X\bigl(X - 2\bigr)\)\\
\addlinespace[1.5pt]
$61$ & $(61,1)$ & $61\mathrm{a}$, $61[2]$ & $T_{19}$ & \(\bigl(X + 4\bigr)\bigl(X^{3} - 48 X - 20\bigr)\)\\
\addlinespace[1.5pt]
$62$ & $(2,31)$ & $62\mathrm{a}$, $62[2]$ & $T_{5}$ & \(\bigl(X + 2\bigr)\bigl(X^{2} - 12\bigr)\)\\*
$62$ & $(31,2)$ & $31[1]$, $62\mathrm{a}$, $62[2]$ & $T_{17}$ & \(\bigl(X + 6\bigr)\bigl(X^{2} - 12\bigr)\bigl(X^{2} - 6 X + 4\bigr)\)\\
\addlinespace[1.5pt]
$63$ & $(7,9)$ & $21\mathrm{a}$, $63\mathrm{a}$, $63[2]$ & $T_{2}$ & \(\bigl(X + 1\bigr)\bigl(X - 1\bigr)\bigl(X^{2} - 3\bigr)\)\\*
$63$ & $(63,1)$ & $63\mathrm{a}$, $63[2]$ & $T_{23}$ & \(X\bigl(X^{2} - 12\bigr)\)\\
\addlinespace[1.5pt]
$65$ & $(5,13)$ & $65\mathrm{a}$, $65[2]$, $65[3]$ & $T_{2}$ & \(\bigl(X + 1\bigr)\bigl(X^{2} + 2 X - 1\bigr)\bigl(X^{2} - 3\bigr)\)\\*
$65$ & $(13,5)$ & $65\mathrm{a}$, $65[2]$, $65[3]$ & $T_{2}$ & \(\bigl(X + 1\bigr)\bigl(X^{2} + 2 X - 1\bigr)\bigl(X^{2} - 3\bigr)\)\\
\addlinespace[1.5pt]
$66$ & $(2,33)$ & $66\mathrm{a}$, $66\mathrm{c}$, $66\mathrm{b}$ & $T_{5}$ & \(X\bigl(X + 4\bigr)\bigl(X - 2\bigr)\)\\*
$66$ & $(3,22)$ & $33\mathrm{a}$, $66\mathrm{a}$, $66\mathrm{c}$, $66\mathrm{b}$ & $T_{5}$ & \(X\bigl(X + 2\bigr)\bigl(X + 4\bigr)\bigl(X - 2\bigr)\)\\*
$66$ & $(11,6)$ & $11\mathrm{a}$, $33\mathrm{a}$, $66\mathrm{a}$, $66\mathrm{c}$, $66\mathrm{b}$ & $T_{5}$ & \(X\bigl(X + 2\bigr)\bigl(X + 4\bigr)\bigl(X - 1\bigr)\bigl(X - 2\bigr)\)\\*
$66$ & $(66,1)$ & $66\mathrm{a}$, $66\mathrm{c}$, $66\mathrm{b}$ & $T_{5}$ & \(X\bigl(X + 4\bigr)\bigl(X - 2\bigr)\)\\
\addlinespace[1.5pt]
$67$ & $(67,1)$ & $67\mathrm{a}$, $67[2]$, $67[3]$ & $T_{7}$ & \(\bigl(X + 2\bigr)\bigl(X^{2} + X - 11\bigr)\bigl(X^{2} - X - 1\bigr)\)\\
\addlinespace[1.5pt]
$68$ & $(17,4)$ & $17\mathrm{a}$, $34\mathrm{a}$, $68[1]$ & $T_{5}$ & \(X\bigl(X + 2\bigr)\bigl(X^{2} - 12\bigr)\)\\*
$68$ & $(68,1)$ & $17\mathrm{a}$, $68[1]$ & $T_{5}$ & \(\bigl(X + 2\bigr)\bigl(X^{2} - 12\bigr)\)\\
\addlinespace[1.5pt]
$69$ & $(3,23)$ & $69\mathrm{a}$, $69[2]$ & $T_{2}$ & \(\bigl(X - 1\bigr)\bigl(X^{2} - 5\bigr)\)\\*
$69$ & $(23,3)$ & $23[1]$, $69\mathrm{a}$, $69[2]$ & $T_{2}$ & \(\bigl(X - 1\bigr)\bigl(X^{2} + X - 1\bigr)\bigl(X^{2} - 5\bigr)\)\\
\addlinespace[1.5pt]
$70$ & $(2,35)$ & $14\mathrm{a}$, $70\mathrm{a}$ & $T_{3}$ & \(X\bigl(X + 2\bigr)\)\\*
$70$ & $(5,14)$ & $35\mathrm{a}$, $35[2]$, $70\mathrm{a}$ & $T_{3}$ & \(X\bigl(X - 1\bigr)\bigl(X^{2} + X - 4\bigr)\)\\*
$70$ & $(7,10)$ & $14\mathrm{a}$, $35\mathrm{a}$, $35[2]$, $70\mathrm{a}$ & $T_{3}$ & \(X\bigl(X + 2\bigr)\bigl(X - 1\bigr)\bigl(X^{2} + X - 4\bigr)\)\\*
$70$ & $(70,1)$ & $70\mathrm{a}$ & $T_{3}$ & \(X\)\\
\addlinespace[1.5pt]
$71$ & $(71,1)$ & $71[1]$, $71[2]$ & $T_{2}$ & \(\bigl(X^{3} + X^{2} - 4 X - 3\bigr)\bigl(X^{3} - 5 X + 3\bigr)\)\\
\addlinespace[1.5pt]
$72$ & $(8,9)$ & $24\mathrm{a}$, $72\mathrm{a}$ & $T_{5}$ & \(\bigl(X + 2\bigr)\bigl(X - 2\bigr)\)\\*
$72$ & $(72,1)$ & $72\mathrm{a}$ & $T_{7}$ & \(X\)\\
\addlinespace[1.5pt]
$73$ & $(73,1)$ & $73\mathrm{a}$, $73[2]$, $73[3]$ & $T_{3}$ & \(X\bigl(X^{2} + 3 X + 1\bigr)\bigl(X^{2} - X - 3\bigr)\)\\
\addlinespace[1.5pt]
$74$ & $(2,37)$ & $74[1]$, $74[2]$ & $T_{5}$ & \(\bigl(X^{2} + X - 3\bigr)\bigl(X^{2} - X - 11\bigr)\)\\*
$74$ & $(37,2)$ & $37\mathrm{b}$, $37\mathrm{a}$, $74[1]$, $74[2]$ & $T_{5}$ & \(X\bigl(X + 2\bigr)\bigl(X^{2} + X - 3\bigr)\bigl(X^{2} - X - 11\bigr)\)\\
\addlinespace[1.5pt]
$75$ & $(3,25)$ & $15\mathrm{a}$, $75\mathrm{a}$, $75\mathrm{b}$, $75\mathrm{c}$ & $T_{2}$ & \(\bigl(X + 1\bigr)\bigl(X + 2\bigr)\bigl(X - 1\bigr)\bigl(X - 2\bigr)\)\\*
$75$ & $(75,1)$ & $75\mathrm{a}$, $75\mathrm{b}$, $75\mathrm{c}$ & $T_{7}$ & \(X\bigl(X + 3\bigr)\bigl(X - 3\bigr)\)\\
\addlinespace[1.5pt]
$76$ & $(19,4)$ & $19\mathrm{a}$, $38\mathrm{b}$, $38\mathrm{a}$, $76\mathrm{a}$ & $T_{5}$ & \(X\bigl(X + 1\bigr)\bigl(X + 4\bigr)\bigl(X - 3\bigr)\)\\*
$76$ & $(76,1)$ & $19\mathrm{a}$, $76\mathrm{a}$ & $T_{23}$ & \(X\bigl(X - 8\bigr)\)\\
\addlinespace[1.5pt]
$77$ & $(7,11)$ & $77\mathrm{c}$, $77\mathrm{b}$, $77\mathrm{a}$, $77[4]$ & $T_{19}$ & \(X\bigl(X + 6\bigr)\bigl(X - 2\bigr)\bigl(X^{2} - 4 X - 16\bigr)\)\\*
$77$ & $(11,7)$ & $11\mathrm{a}$, $77\mathrm{c}$, $77\mathrm{b}$, $77\mathrm{a}$, $77[4]$ & $T_{3}$ & \(\begin{aligned}[t]&\bigl(X + 1\bigr)\bigl(X + 3\bigr)\bigl(X - 1\bigr)\bigl(X - 2\bigr)\\ &{}\times \bigl(X^{2} - 2 X - 4\bigr)\end{aligned}\)\\
\addlinespace[1.5pt]
$78$ & $(2,39)$ & $26\mathrm{b}$, $26\mathrm{a}$, $78\mathrm{a}$ & $T_{5}$ & \(\bigl(X + 1\bigr)\bigl(X + 3\bigr)\bigl(X - 2\bigr)\)\\*
$78$ & $(3,26)$ & $39\mathrm{a}$, $39[2]$, $78\mathrm{a}$ & $T_{19}$ & \(X\bigl(X + 8\bigr)\bigl(X^{2} - 8\bigr)\)\\*
$78$ & $(13,6)$ & $26\mathrm{b}$, $26\mathrm{a}$, $39\mathrm{a}$, $39[2]$, $78\mathrm{a}$ & $T_{19}$ & \(X\bigl(X + 8\bigr)\bigl(X - 2\bigr)\bigl(X - 6\bigr)\bigl(X^{2} - 8\bigr)\)\\*
$78$ & $(78,1)$ & $78\mathrm{a}$ & $T_{23}$ & \(X\)\\
\addlinespace[1.5pt]
$79$ & $(79,1)$ & $79\mathrm{a}$, $79[2]$ & $T_{2}$ & \(\bigl(X + 1\bigr)\bigl(X^{5} - 6 X^{3} + 8 X - 1\bigr)\)\\
\addlinespace[1.5pt]
$80$ & $(5,16)$ & $20\mathrm{a}$, $40\mathrm{a}$, $80\mathrm{b}$, $80\mathrm{a}$ & $T_{7}$ & \(\bigl(X + 2\bigr)\bigl(X + 4\bigr)\bigl(X - 2\bigr)\bigl(X - 4\bigr)\)\\*
$80$ & $(80,1)$ & $20\mathrm{a}$, $80\mathrm{b}$, $80\mathrm{a}$ & $T_{3}$ & \(X\bigl(X + 2\bigr)\bigl(X - 2\bigr)\)\\
\addlinespace[1.5pt]
$82$ & $(2,41)$ & $82\mathrm{a}$, $82[2]$ & $T_{3}$ & \(\bigl(X + 2\bigr)\bigl(X^{2} - 2\bigr)\)\\*
$82$ & $(41,2)$ & $41[1]$, $82\mathrm{a}$, $82[2]$ & $T_{3}$ & \(\bigl(X + 2\bigr)\bigl(X^{2} - 2\bigr)\bigl(X^{3} - 4 X + 2\bigr)\)\\
\addlinespace[1.5pt]
$83$ & $(83,1)$ & $83\mathrm{a}$, $83[2]$ & $T_{2}$ & \(\begin{aligned}[t]&\bigl(X + 1\bigr)\\ &{}\times \bigl(X^{6} - X^{5} - 9 X^{4} + 7 X^{3}\\ &\quad{}+ 20 X^{2} - 12 X - 8\bigr)\end{aligned}\)\\
\addlinespace[1.5pt]
$84$ & $(3,28)$ & $21\mathrm{a}$, $42\mathrm{a}$, $84\mathrm{a}$, $84\mathrm{b}$ & $T_{17}$ & \(X\bigl(X + 4\bigr)\bigl(X + 6\bigr)\bigl(X - 2\bigr)\)\\*
$84$ & $(7,12)$ & $14\mathrm{a}$, $21\mathrm{a}$, $42\mathrm{a}$, $84\mathrm{a}$, $84\mathrm{b}$ & $T_{11}$ & \(X\bigl(X + 4\bigr)\bigl(X + 6\bigr)\bigl(X - 2\bigr)\bigl(X - 4\bigr)\)\\*
$84$ & $(12,7)$ & $21\mathrm{a}$, $84\mathrm{a}$, $84\mathrm{b}$ & $T_{5}$ & \(X\bigl(X + 2\bigr)\bigl(X - 4\bigr)\)\\*
$84$ & $(28,3)$ & $21\mathrm{a}$, $84\mathrm{a}$, $84\mathrm{b}$ & $T_{5}$ & \(X\bigl(X + 2\bigr)\bigl(X - 4\bigr)\)\\
\addlinespace[1.5pt]
$85$ & $(5,17)$ & $85\mathrm{a}$, $85[2]$, $85[3]$ & $T_{19}$ & \(X\bigl(X^{2} - 4 X - 8\bigr)\bigl(X^{2} - 8\bigr)\)\\*
$85$ & $(17,5)$ & $17\mathrm{a}$, $85\mathrm{a}$, $85[2]$, $85[3]$ & $T_{19}$ & \(X\bigl(X + 4\bigr)\bigl(X^{2} - 4 X - 8\bigr)\bigl(X^{2} - 8\bigr)\)\\
\addlinespace[1.5pt]
$86$ & $(2,43)$ & $86[1]$, $86[2]$ & $T_{3}$ & \(\bigl(X^{2} + X - 5\bigr)\bigl(X^{2} - X - 1\bigr)\)\\*
$86$ & $(43,2)$ & $43\mathrm{a}$, $43[2]$, $86[1]$, $86[2]$ & $T_{3}$ & \(\bigl(X + 2\bigr)\bigl(X^{2} + X - 5\bigr)\bigl(X^{2} - 2\bigr)\bigl(X^{2} - X - 1\bigr)\)\\
\addlinespace[1.5pt]
$87$ & $(3,29)$ & $87[1]$, $87[2]$ & $T_{5}$ & \(\bigl(X^{2} - 2 X - 4\bigr)\bigl(X^{3} - 16 X + 8\bigr)\)\\*
$87$ & $(29,3)$ & $29[1]$, $87[1]$, $87[2]$ & $T_{7}$ & \(\bigl(X^{2} + 4 X - 1\bigr)\bigl(X^{2} - 8\bigr)\bigl(X^{3} - 4 X^{2} - X + 8\bigr)\)\\
\addlinespace[1.5pt]
$88$ & $(8,11)$ & $88\mathrm{a}$, $88[2]$ & $T_{13}$ & \(X\bigl(X^{2} + 2 X - 16\bigr)\)\\*
$88$ & $(11,8)$ & $11\mathrm{a}$, $44\mathrm{a}$, $88\mathrm{a}$, $88[2]$ & $T_{13}$ & \(X\bigl(X + 4\bigr)\bigl(X - 4\bigr)\bigl(X^{2} + 2 X - 16\bigr)\)\\
\addlinespace[1.5pt]
$89$ & $(89,1)$ & $89\mathrm{b}$, $89\mathrm{a}$, $89[3]$ & $T_{3}$ & \(\begin{aligned}[t]&\bigl(X + 1\bigr)\bigl(X - 2\bigr)\\ &{}\times \bigl(X^{5} + 3 X^{4} - 4 X^{3} - 16 X^{2} - 9 X - 1\bigr)\end{aligned}\)\\
\addlinespace[1.5pt]
$90$ & $(2,45)$ & $30\mathrm{a}$, $90\mathrm{a}$, $90\mathrm{c}$, $90\mathrm{b}$ & $T_{7}-T_{17}$ & \(\bigl(X + 10\bigr)\bigl(X + 4\bigr)\bigl(X - 2\bigr)\bigl(X - 8\bigr)\)\\*
$90$ & $(5,18)$ & $15\mathrm{a}$, $30\mathrm{a}$, $45\mathrm{a}$, $90\mathrm{a}$, $90\mathrm{c}$, $90\mathrm{b}$ & $T_{11}-T_{29}$ & \(\begin{aligned}[t]&\bigl(X + 12\bigr)\bigl(X + 2\bigr)\bigl(X + 6\bigr)\\ &{}\times \bigl(X - 12\bigr)\bigl(X - 2\bigr)\bigl(X - 6\bigr)\end{aligned}\)\\*
$90$ & $(18,5)$ & $90\mathrm{a}$, $90\mathrm{c}$, $90\mathrm{b}$ & $T_{11}$ & \(X\bigl(X + 6\bigr)\bigl(X - 6\bigr)\)\\*
$90$ & $(45,2)$ & $45\mathrm{a}$, $90\mathrm{a}$, $90\mathrm{c}$, $90\mathrm{b}$ & $T_{11}$ & \(X\bigl(X + 6\bigr)\bigl(X - 4\bigr)\bigl(X - 6\bigr)\)\\
\addlinespace[1.5pt]
$91$ & $(7,13)$ & $91\mathrm{b}$, $91\mathrm{a}$, $91[3]$, $91[4]$ & $T_{2}$ & \(X\bigl(X + 2\bigr)\bigl(X^{2} - 2\bigr)\bigl(X^{3} - X^{2} - 4 X + 2\bigr)\)\\*
$91$ & $(13,7)$ & $91\mathrm{b}$, $91\mathrm{a}$, $91[3]$, $91[4]$ & $T_{2}$ & \(X\bigl(X + 2\bigr)\bigl(X^{2} - 2\bigr)\bigl(X^{3} - X^{2} - 4 X + 2\bigr)\)\\
\addlinespace[1.5pt]
$92$ & $(23,4)$ & $23[1]$, $46\mathrm{a}$, $92\mathrm{a}$, $92\mathrm{b}$ & $T_{3}$ & \(X\bigl(X + 3\bigr)\bigl(X - 1\bigr)\bigl(X^{2} - 5\bigr)\)\\*
$92$ & $(92,1)$ & $23[1]$, $92\mathrm{a}$, $92\mathrm{b}$ & $T_{3}$ & \(\bigl(X + 3\bigr)\bigl(X - 1\bigr)\bigl(X^{2} - 5\bigr)\)\\
\addlinespace[1.5pt]
$93$ & $(3,31)$ & $93[1]$, $93[2]$ & $T_{2}$ & \(\bigl(X^{2} + 3 X + 1\bigr)\bigl(X^{3} - 4 X + 1\bigr)\)\\*
$93$ & $(31,3)$ & $31[1]$, $93[1]$, $93[2]$ & $T_{2}$ & \(\bigl(X^{2} + 3 X + 1\bigr)\bigl(X^{2} - X - 1\bigr)\bigl(X^{3} - 4 X + 1\bigr)\)\\
\addlinespace[1.5pt]
$94$ & $(2,47)$ & $94\mathrm{a}$, $94[2]$ & $T_{3}$ & \(X\bigl(X^{2} - 8\bigr)\)\\*
$94$ & $(47,2)$ & $47[1]$, $94\mathrm{a}$, $94[2]$ & $T_{3}$ & \(X\bigl(X^{2} - 8\bigr)\bigl(X^{4} - 7 X^{2} + 4 X + 1\bigr)\)\\
\addlinespace[1.5pt]
$95$ & $(5,19)$ & $95[1]$, $95[2]$ & $T_{7}$ & \(\begin{aligned}[t]&\bigl(X^{3} - 16 X + 16\bigr)\\ &{}\times \bigl(X^{4} - 4 X^{3} - 16 X^{2} + 48 X + 32\bigr)\end{aligned}\)\\*
$95$ & $(19,5)$ & $19\mathrm{a}$, $95[1]$, $95[2]$ & $T_{2}$ & \(\begin{aligned}[t]&X\bigl(X^{3} - X^{2} - 3 X + 1\bigr)\\ &{}\times \bigl(X^{4} + 2 X^{3} - 6 X^{2} - 8 X + 9\bigr)\end{aligned}\)\\
\addlinespace[1.5pt]
$96$ & $(3,32)$ & $24\mathrm{a}$, $48\mathrm{a}$, $96\mathrm{a}$, $96\mathrm{b}$ & $T_{31}$ & \(\bigl(X + 4\bigr)\bigl(X + 8\bigr)\bigl(X - 4\bigr)\bigl(X - 8\bigr)\)\\*
$96$ & $(32,3)$ & $24\mathrm{a}$, $32\mathrm{a}$, $96\mathrm{a}$, $96\mathrm{b}$ & $T_{31}$ & \(X\bigl(X + 4\bigr)\bigl(X - 4\bigr)\bigl(X - 8\bigr)\)\\
\addlinespace[1.5pt]
$97$ & $(97,1)$ & $97[1]$, $97[2]$ & $T_{3}$ & \(\bigl(X^{3} + 4 X^{2} + 3 X - 1\bigr)\bigl(X^{4} - 5 X^{2} - X + 4\bigr)\)\\
\addlinespace[1.5pt]
$98$ & $(2,49)$ & $14\mathrm{a}$, $98\mathrm{a}$, $98[2]$ & $T_{3}$ & \(\bigl(X + 2\bigr)\bigl(X - 2\bigr)\bigl(X^{2} - 2\bigr)\)\\*
$98$ & $(98,1)$ & $98\mathrm{a}$, $98[2]$ & $T_{5}$ & \(X\bigl(X^{2} - 8\bigr)\)\\
\addlinespace[1.5pt]
$99$ & $(11,9)$ & $11\mathrm{a}$, $33\mathrm{a}$, $99\mathrm{d}$, $99\mathrm{c}$, $99\mathrm{b}$, $99\mathrm{a}$ & $T_{5}$ & \(\begin{aligned}[t]&\bigl(X + 1\bigr)\bigl(X + 2\bigr)\bigl(X + 4\bigr)\\ &{}\times \bigl(X - 1\bigr)\bigl(X - 2\bigr)\bigl(X - 4\bigr)\end{aligned}\)\\*
$99$ & $(99,1)$ & $11\mathrm{a}$, $99\mathrm{d}$, $99\mathrm{c}$, $99\mathrm{b}$, $99\mathrm{a}$ & $T_{5}$ & \(\bigl(X + 1\bigr)\bigl(X + 4\bigr)\bigl(X - 1\bigr)\bigl(X - 2\bigr)\bigl(X - 4\bigr)\)\\
\end{longtable}
\endgroup

\bibliographystyle{amsplain}
\bibliography{TQF}

@article {BSZ19 ,
      NOTE = {\href{https://doi.org/10.1090/tran/7575}{doi:10.1090/tran/7575}},
           AUTHOR = {Boylan, Hatice and Skoruppa, Nils-Peter and Zhou, Haigang},
            TITLE = {Counting zeros in quaternion algebras using {J}acobi forms},
          JOURNAL = {Trans. Amer. Math. Soc.},
         FJOURNAL = {Transactions of the American Mathematical Society},
           VOLUME = {371},
             YEAR = {2019},
           NUMBER = {9},
            PAGES = {6487--6509},
             ISSN = {0002-9947},
          MRCLASS = {11F50 (11R52)},
         MRNUMBER = {3937334},
       MRREVIEWER = {Nicol\'{a}s Sirolli},
              DOI = {10.1090/tran/7575},
              URL = {https://doi.org/10.1090/tran/7575},
       }

@book {Voi21,
    AUTHOR = {Voight, John},
     TITLE = {Quaternion algebras},
    SERIES = {Graduate Texts in Mathematics},
    VOLUME = {288},
 PUBLISHER = {Springer, Cham},
      YEAR = {[2021] \copyright 2021},
     PAGES = {xxiii+885},
      ISBN = {978-3-030-56692-0; 978-3-030-56694-4},
   MRCLASS = {11R52 (11-02 11E12 11F06 16H05 16U60 20H10)},
  MRNUMBER = {4279905},
       DOI = {10.1007/978-3-030-56694-4},
       URL = {https://doi.org/10.1007/978-3-030-56694-4},
      NOTE = {Page locators refer to the author's version 0.9.28, May 20, 2021},
}

@article {LSZ22,
      NOTE = {\href{https://doi.org/10.1016/j.jnt.2021.07.025}{doi:10.1016/j.jnt.2021.07.025}. Page locators refer to the 2021 journal pre-proof},
	AUTHOR = {Li, Yan-Bin and Skoruppa, Nils-Peter and Zhou, Haigang},
	TITLE = {Eichler orders and {J}acobi forms of squarefree level},
	JOURNAL = {J. Number Theory},
	FJOURNAL = {Journal of Number Theory},
	VOLUME = {236},
	YEAR = {2022},
	PAGES = {349--387},
	ISSN = {0022-314X,1096-1658},
	MRCLASS = {11F50 (11R52)},
	MRNUMBER = {4395355},
	MRREVIEWER = {Nicol\'{a}s\ Sirolli},
	DOI = {10.1016/j.jnt.2021.07.025},
	URL = {https://doi.org/10.1016/j.jnt.2021.07.025},
}

@article {Piz80,
    AUTHOR = {Pizer, Arnold},
     TITLE = {Theta series and modular forms of level {$p\sp{2}M$}},
   JOURNAL = {Compositio Math.},
  FJOURNAL = {Compositio Mathematica},
    VOLUME = {40},
      YEAR = {1980},
    NUMBER = {2},
     PAGES = {177--241},
      ISSN = {0010-437X,1570-5846},
   MRCLASS = {10D12 (10C15)},
  MRNUMBER = {563541},
MRREVIEWER = {A.\ N.\ Andrianov},
       URL = {http://www.numdam.org/item?id=CM_1980__40_2_177_0},
}

@article {Hij74,
    AUTHOR = {Hijikata, Hiroaki},
     TITLE = {Explicit formula of the traces of {H}ecke operators for
              {$\Gamma \sb{0}(N)$}},
   JOURNAL = {J. Math. Soc. Japan},
  FJOURNAL = {Journal of the Mathematical Society of Japan},
    VOLUME = {26},
      YEAR = {1974},
     PAGES = {56--82},
      ISSN = {0025-5645,1881-1167},
   MRCLASS = {10D05},
  MRNUMBER = {337783},
MRREVIEWER = {M.\ Eichler},
       DOI = {10.2969/jmsj/02610056},
       URL = {https://doi.org/10.2969/jmsj/02610056},
}

@article {HPS89,
    AUTHOR = {Hijikata, Hiroaki and Pizer, Arnold K. and Shemanske, Thomas
              R.},
     TITLE = {The basis problem for modular forms on {$\Gamma_0(N)$}},
   JOURNAL = {Mem. Amer. Math. Soc.},
  FJOURNAL = {Memoirs of the American Mathematical Society},
    VOLUME = {82},
      YEAR = {1989},
    NUMBER = {418},
     PAGES = {vi+159},
      ISSN = {0065-9266,1947-6221},
   MRCLASS = {11F11},
  MRNUMBER = {960090},
MRREVIEWER = {Minking\ Eie},
       DOI = {10.1090/memo/0418},
       URL = {https://doi.org/10.1090/memo/0418},
}

@misc{LWZ1,
      title={On trace-zero norm forms of orders of rational quaternion algebras with applications}, 
      author={Yifan Luo and Tianze Wang and Haigang Zhou},
      year={2026},
      howpublished={\href{https://arxiv.org/abs/2610.14613v1}{arXiv:2610.14613v1}},
      eprint={2610.14613v1},
      archivePrefix={arXiv},
      primaryClass={math.NT},
      url={https://arxiv.org/abs/2610.14613v1},
      note={Version dated October 10, 2026}
}

@article {Aygin,
    AUTHOR = {Aygin, Zafer Selcuk},
     TITLE = {Projections of modular forms on {E}isenstein series and its
              application to {S}iegel's formula},
   JOURNAL = {Ramanujan J.},
  FJOURNAL = {Ramanujan Journal. An International Journal Devoted to the
              Areas of Mathematics Influenced by Ramanujan},
    VOLUME = {57},
      YEAR = {2022},
    NUMBER = {4},
     PAGES = {1223--1252},
      ISSN = {1382-4090,1572-9303},
   MRCLASS = {11F11 (11E20 11E25 11F20 11F27 11F30)},
  MRNUMBER = {4394005},
MRREVIEWER = {Eb\'en\'ezer\ Ntienjem},
       DOI = {10.1007/s11139-021-00537-1},
       URL = {https://doi.org/10.1007/s11139-021-00537-1},
}

@article{Brz95,
  author = {Brzezi\'nski, J.},
  title = {Definite quaternion orders of class number one},
  journal = {J. Th\'eor. Nombres Bordeaux},
  volume = {7},
  number = {1},
  year = {1995},
  pages = {93--96},
  doi = {10.5802/jtnb.132},
  note = {\href{https://doi.org/10.5802/jtnb.132}{doi:10.5802/jtnb.132}}
}

@article{Brz98,
  author = {Brzezi\'nski, J.},
  title = {On traces of the {Brandt--Eichler} matrices},
  journal = {J. Th\'eor. Nombres Bordeaux},
  volume = {10},
  number = {2},
  year = {1998},
  pages = {273--285},
  doi = {10.5802/jtnb.228},
  note = {\href{https://doi.org/10.5802/jtnb.228}{doi:10.5802/jtnb.228}}
}

@book{Cremona,
  author = {Cremona, J. E.},
  title = {Algorithms for Modular Elliptic Curves},
  edition = {Second},
  publisher = {Cambridge University Press},
  address = {Cambridge},
  year = {1997}
}

@misc{CremonaData,
  author = {Cremona, J. E.},
  title = {Elliptic curve data},
  howpublished = {\href{https://github.com/JohnCremona/ecdata/blob/052d21ef383c1416dd98017c9ae55158822d29ac/allcurves/allcurves.00000-09999}{\texttt{ecdata}, file \texttt{allcurves.00000-09999}}},
  note = {Records of conductor at most $100$}
}

@incollection {KS,
    AUTHOR = {Katsurada, Hidenori and Schulze-Pillot, Rainer},
     TITLE = {Genus theta series, {H}ecke operators and the basis problem
              for {E}isenstein series},
 BOOKTITLE = {Automorphic forms and zeta functions},
     PAGES = {234--261},
 PUBLISHER = {World Sci. Publ., Hackensack, NJ},
      YEAR = {2006},
      ISBN = {981-256-632-5},
   MRCLASS = {11F27 (11F25 11F46)},
  MRNUMBER = {2208777},
MRREVIEWER = {David\ K.\ Penniston},
       DOI = {10.1142/9789812774415\_0011},
       URL = {https://doi.org/10.1142/9789812774415_0011},
      NOTE = {Preprint \href{https://arxiv.org/abs/math/0508613v2}{arXiv:math/0508613v2}},
}

@article{Li,
  author = {Li, Yan-Bin},
  title = {Applications of a {Siegel}-like formula of {Eichler} orders},
  journal = {J. Number Theory},
  volume = {278},
  year = {2026},
  pages = {64--111},
  doi = {10.1016/j.jnt.2025.04.010},
  note = {\href{https://doi.org/10.1016/j.jnt.2025.04.010}{doi:10.1016/j.jnt.2025.04.010}}
}

@misc{LWZ2,
  author = {Luo, Yifan and Wang, Tianze and Zhou, Haigang},
  title = {Ternary quadratic genera and generalized {Hurwitz} class numbers via quaternion orders},
  year = {2026},
  howpublished = {\href{https://arxiv.org/abs/2611.12528v1}{arXiv:2611.12528v1}},
  eprint = {2611.12528v1},
  archivePrefix = {arXiv},
  primaryClass = {math.NT},
  url = {https://arxiv.org/abs/2611.12528v1},
  note = {Version dated November 9, 2026}
}

@misc{PARI,
  author = {{The PARI Group}},
  title = {{PARI/GP}},
  howpublished = {\url{https://pari.math.u-bordeaux.fr/}},
  note = {Version 2.17.2. Section and page locators refer to the \emph{User's Guide to PARI/GP} for this version}
}

@book{Ono,
  author = {Ono, K.},
  title = {The Web of Modularity: Arithmetic of the Coefficients of Modular Forms and {$q$}-Series},
  series = {CBMS Regional Conference Series in Mathematics},
  volume = {102},
  publisher = {American Mathematical Society},
  address = {Providence, RI},
  year = {2004}
}

@book{Shimura,
  author = {Shimura, G.},
  title = {Introduction to the Arithmetic Theory of Automorphic Functions},
  publisher = {Princeton University Press},
  address = {Princeton, NJ},
  year = {1971},
  note = {First Princeton paperback printing, 1994}
}

@book{Stein,
  author = {Stein, W.},
  title = {Modular Forms, a Computational Approach},
  series = {Graduate Studies in Mathematics},
  volume = {79},
  publisher = {American Mathematical Society},
  address = {Providence, RI},
  year = {2007},
  note = {\url{https://wstein.org/books/modform/}}
}

@book{JacquetLanglands,
  author = {Jacquet, H. and Langlands, R. P.},
  title = {Automorphic Forms on {$\mathrm{GL}(2)$}},
  series = {Lecture Notes in Mathematics},
  volume = {114},
  publisher = {Springer},
  address = {Berlin},
  year = {1970}
}

@article{BadulescuRenard2010,
  author = {Badulescu, A. I. and Renard, D.},
  title = {Unitary dual of {$\mathrm{GL}(n)$} at archimedean places
           and global {Jacquet--Langlands} correspondence},
  journal = {Compos. Math.},
  volume = {146},
  year = {2010},
  pages = {1115--1164},
  doi = {10.1112/S0010437X10004707}
}

@book{BushnellHenniart,
  author = {Bushnell, C. J. and Henniart, G.},
  title = {The Local {Langlands} Conjecture for {$\mathrm{GL}(2)$}},
  series = {Grundlehren der mathematischen Wissenschaften},
  volume = {335},
  publisher = {Springer-Verlag},
  address = {Berlin},
  year = {2006},
  isbn = {978-3-540-31486-8}
}

@article{Casselman,
  author = {Casselman, W.},
  title = {On some results of {Atkin} and {Lehner}},
  journal = {Math. Ann.},
  volume = {201},
  year = {1973},
  pages = {301--314}
}

@article{Tunnell,
  author = {Tunnell, J. B.},
  title = {Local {$\epsilon$}-factors and characters of {$\mathrm{GL}(2)$}},
  journal = {Amer. J. Math.},
  volume = {105},
  number = {6},
  year = {1983},
  pages = {1277--1307}
}

@article{Saito,
  author = {Saito, H.},
  title = {On {Tunnell}'s formula for characters of {$\mathrm{GL}(2)$}},
  journal = {Compositio Math.},
  volume = {85},
  number = {1},
  year = {1993},
  pages = {99--108}
}
\end{document}